\documentclass[11pt]{article}
\usepackage[a4paper,margin=26mm]{geometry}
\usepackage[T1]{fontenc}
\usepackage{lmodern}
\usepackage[utf8]{inputenc}
\usepackage{amsmath,amssymb,amsthm,mathtools}
\usepackage{mathrsfs,microtype}
\usepackage[english]{babel}
\usepackage{enumitem}
\usepackage{xcolor}
\usepackage{hyperref}
\hypersetup{colorlinks=true,linkcolor=blue,citecolor=blue,urlcolor=blue,
  pdftitle={A stochastic Taylor expansion for functionals of continuous martingales}}
\allowdisplaybreaks[2]
\numberwithin{equation}{section}
\newtheorem{theorem}{Theorem}[section]
\newtheorem{lemma}[theorem]{Lemma}
\newtheorem{corollary}[theorem]{Corollary}
\newtheorem{proposition}[theorem]{Proposition}
\theoremstyle{definition}
\newtheorem{definition}[theorem]{Definition}

\theoremstyle{remark}
\newtheorem{remark}[theorem]{Remark}
\theoremstyle{definition}
\newtheorem{example}[theorem]{Example}       
\newcommand{\R}{\mathbb R}

\newcommand{\I}{\mathcal I}

\newcommand{\E}{\mathbb E}
\newcommand{\A}{\mathcal A^2}
\newcommand{\M}{\mathcal M^2(X)}
\newcommand{\Lx}{\mathcal L^2(X)}
\newcommand{\Sn}[1]{\mathcal S^{#1,2}(X)}
\newcommand{\grad}{\nabla_X}
\newcommand{\J}{\mathsf J}
\newcommand{\Hh}{\mathsf H}
\newcommand{\drift}{\mathsf b}
\newcommand{\norm}[1]{\left\lVert #1\right\rVert}
\newcommand{\inner}[2]{\left\langle #1,#2\right\rangle}
\DeclareMathOperator{\Id}{Id}

\usepackage[]{todonotes}

\reversemarginpar

\title{\Large A stochastic Taylor expansion for functionals of continuous martingales}
\author{Rama Cont\footnote{Mathematical Institute, University of Oxford.  {\tt Rama.Cont@maths.ox.ac.uk}} \ and Arman Khaledian\footnote{Zanista AI Ltd, London. {\tt arman.khaledian@zanista.ai}} }
\date{November 2026}

\begin{document}
\maketitle
\begin{abstract}
Let $X$ be a continuous martingale with the predictable representation
property and bounded quadratic variation with strictly positive Lebesgue
density. We consider Sobolev spaces of non-anticipative functionals of $X$, defined through weak functional derivatives,
and express such functionals as a sum of iterated It\^o integrals with respect to $X$, with uniquely determined adapted
finite-variation coefficients and a remainder which takes the form of an
iterated It\^o integral of order $n$. The coefficients, together with the
$n$-th vertical derivative, define an isomorphism onto a product of
Hilbert spaces, with norm-equivalence constants independent of $n$. 
When the vertical derivatives grow at most geometrically, the isomorphism
extends to infinite order, onto a weighted $\ell^2$ space of coefficient
sequences. The expansion converges in every Sobolev norm if the squared
$L^2$ norm of the $n$-th vertical derivative is bounded by
$C\,n!\,L^{2n}$ with $\|[X]_T\|_\infty L^2<1$. When $X$ is a Gaussian martingale, an exact formula for the
mean-square remainder yields a necessary and sufficient condition for
convergence and a radius of convergence measured in quadratic variation.
These criteria are sharp: for the bounded martingale with terminal value
$\exp(-\lambda\int_0^TW_s^2\,ds)$, which has vertical derivatives of all
orders, the expansion converges on $[0,T]$ if and only if
$\kappa T\tanh(\kappa T)\le1$, where $\kappa=\sqrt{2\lambda}$. At the
critical value it converges in the first Sobolev norm and diverges in the
second. We illustrate the versatility of this expansion through several
explicit examples.
\end{abstract}
Keywords: stochastic Taylor expansion, martingales, martingale representation, semimartingales, functional It\^o calculus, vertical derivative, Malliavin calculus.
\newpage
\tableofcontents\newpage
\section{Introduction}

We study functional expansions of adapted processes driven by a continuous
martingale $X$. When $X$ has a predictable representation property and bounded
 quadratic variation $[X]$ with a strictly positive density, we obtain an expansion in iterated It\^o integrals 
with adapted finite-variation coefficients for adapted processes $Y$ with $n$
weak vertical derivatives along $X$:
\[
 Y_t=\sum_{j=0}^{n-1}\int_{0<t_1<\cdots<t_j<t}
        f_j(Y)_{t_1}\,dX_{t_1}\cdots dX_{t_j}
      +\int_{0<t_1<\cdots<t_n<t}
        (\grad^nY)_{t_1}\,dX_{t_1}\cdots dX_{t_n}
\]
where $\grad Y$ is the weak vertical derivative of $Y$ with respect to $X$ \cite{CF} and the coefficient $f_j(Y)$ is the initial value
of $\grad^jY$ plus its finite-variation part; the term $j=0$ is
$f_0(Y)_t$. 
We identify spaces of semimartingales for which the expansion applies and study the convergence of the expansion 
as $n\to\infty$.

Theorem~\ref{thm:finite} shows that the expansion holds for every $Y$ in
the Sobolev space $\Sn{n}$ of processes with $n$ weak vertical
derivatives. Conversely, every choice of $n$ coefficients and of a
square-integrable integrand for the remainder defines a process in
$\Sn{n}$, and the expansion  is unique.
Theorem~\ref{thm:geometry} shows that the map sending $Y$ to its
coefficients and its $n$-th derivative is an isomorphism of $\Sn{n}$ onto
a product of Hilbert spaces, with norm-equivalence constants independent
of $n$. Theorem~\ref{thm:geometry-infinite} extends the isomorphism to
infinite order: 
for processes whose derivatives $\grad^kY$ have first Sobolev norms
  growing at most geometrically in $k$, the full coefficient sequence determines the process through an isomorphism with a weighted \(\ell^2\) space and the expansion converges to $Y$. In both
cases the terms in the expansion are
orthogonal for the Hilbert norm defined by the coefficients, but  not
orthogonal in $L^2(\Omega)$, and the expansion is not the Wiener chaos
expansion, as shown in Example~\ref{ex:sobolev-chaos}.

The expansion need not converge as $n\to\infty$, even for a bounded
process with weak vertical derivatives of every order.
Theorem~\ref{thm:cauchy-hadamard} gives a sufficient condition of
Cauchy--Hadamard type: if the squared $L^2$ norm of $\grad^nY$ is bounded
by $C\,n!\,L^{2n}$  with $\|[X]_T\|_\infty\ L^2<1$, then the expansion converges to $Y$ in every
Sobolev norm. Corollary~\ref{cor:convergence} gives convergence in the
first Sobolev norm under a weaker condition. When $X$ is a Gaussian
martingale, Theorem~\ref{thm:exact-remainder} gives an exact formula for
the mean-square remainder. Corollary~\ref{cor:characterization} deduces a
necessary and sufficient condition for convergence, and a radius of
convergence measured in quadratic variation: the remainder at time $t$
tends to zero in mean square when the quadratic variation of $X$ at $t$
is below the radius, and does not when it is above.

We show in Section \ref{subsec:quadratic-threshold} that these criteria are sharp.  The bounded
martingale
$M_t=\E[\exp(-\lambda\int_0^TW_s^2\,ds)\mid\mathcal F_t]$ where $W$ is a Brownian motion has weak
vertical derivatives of every order, and
Proposition~\ref{prop:smooth-vs-analytic} shows that its expansion
converges on $[0,T]$ if and only if $\kappa T\tanh(\kappa T)\le1$, where
$\kappa=\sqrt{2\lambda}$. At the critical value it converges in the first
Sobolev norm and diverges in the second.
Proposition~\ref{prop:sharpness} shows that $M$ satisfies the condition
of Theorem~\ref{thm:cauchy-hadamard} exactly when
$\kappa T\tanh(\kappa T)<1$, so the constant $1$ in that condition cannot
be improved, and that the radius of convergence of $M$ is
$\min\{T,1/(\kappa\tanh(\kappa T))\}$.

Section~\ref{sec:examples} discusses examples in which the expansion
terminates or the truncation error is bounded explicitly. Formula
\eqref{eq:quadrature} evaluates each term of the expansion by a single
time integral, without nested stochastic integration.
Example~\ref{ex:barrier} treats processes that depend on whether the path
has crossed a barrier before a fixed time. They have weak vertical
derivatives of every order, although they have no regular functional
representation and their terminal values are not Malliavin
differentiable. Section~\ref{sec:euler} considers the terminal value of
an Euler scheme. The martingale with this terminal value may have no
second weak vertical derivative, whereas another adapted process with the
same terminal value has derivatives of every order and an explicit
expansion.
\subsection{Related work}\label{sec:related-work}

Expansions of various types for functionals of stochastic processes have been extensively studied in the literature.
Fliess \cite{Fliess1983} developed causal derivatives and Taylor expansions
for nonlinear input-output functionals. Functional Taylor expansions and Chen-Fliess expansions for stochastic
processes were developed in \cite{LO,BMZ}.
Buckdahn, Ma and Zhang \cite{BMZ} obtain local expansions with iterated Stratonovich integrals,
 combining time derivatives with a
path derivative that agrees with $\nabla_W$ on the common Brownian
domain.
We allow a more general continuous martingale $X$ as driver and iterate only $\nabla_X$, retain the
initial value and finite-variation part of each derivative as the
coefficient of an iterated It\^o integral, and study convergence in
Sobolev norm as the order increases.

Stroock-Taylor expansions obtained by iterating the Clark-Ocone
formula on Wiener space were studied by Stroock \cite{Stroock1987}. Under   Malliavin-Sobolev regularity i.e. $F\in\bigcap_{k\ge1}\mathbb D^{k,2}$, Stroock's formula
\cite{Stroock1987} identifies the Wiener chaos expansion as
\[
 F=\mathbb E[F]+\sum_{k=1}^{\infty}\frac{1}{k!}
 I_k\!\left(\mathbb E[D^kF]\right),
\]
where $I_k$ denotes the multiple Wiener-It\^o integral of order $k$.
The kernels are deterministic and the terms of distinct orders are
orthogonal in $L^2$. At first order, the connection with the weak
vertical derivative is given by
$\nabla_WM_t=\mathbb E[D_tF\mid\mathcal F_t]$ for
$M_t=\mathbb E[F\mid\mathcal F_t]$ and $F\in\mathbb D^{1,2}$
\cite[Theorem~6.1]{CF}. Our expansion  iterates the weak vertical
derivative of a specified adapted process and retains its successive
finite-variation components $\mathsf H\nabla_X^jY$ as coefficients \cite{Khaledian}.
These adapted coefficients may themselves contain arbitrarily high
Wiener chaos orders.

 Asymptotic expansions for the
distributions of martingales and other stochastic functionals  have also been obtained using the Malliavin calculus
\cite{Yoshida1997,KusuokaYoshida2000,NualartYoshida2019}, including
high-order expansions of characteristic functions and local densities
of Wiener functionals \cite{TudorYoshida2023}.

 Infinite vertical
differentiability of weak Euler approximations to Brownian martingales was studied in \cite[Theorem~3.1]{CL2016}.
Section~\ref{sec:euler} explains the relation with the semimartingale Sobolev
spaces and gives an expansion for Euler terminal values.

Kloeden and Platen \cite[Theorem~5.5.1]{KP1992} give an It\^o--Taylor
expansion for smooth functions of a Markov diffusion. When the diffusion
is driven by scalar Brownian motion and the expansion is taken with
respect to that motion, choosing the hierarchical set of pure Brownian
words of length less than $n$ and grouping the time-integral remainder terms with their
corresponding initial-value terms gives \eqref{eq:finite}.
Here the weak vertical derivative yields the expansion for adapted
processes driven by a more general continuous martingale, without any Markov assumption.
Section~\ref{sec:euler} applies the expansion to Euler schemes.

Dupire and Tissot-Daguette \cite[Theorem~3.10]{DTD} expand  smooth
non-anticipative functionals evaluated on a concatenated path into
signature terms using  pathwise horizontal and vertical derivatives and  iterated integrals involving both time
and Stratonovich integration. 
Here, as in  \cite{AC2026},
only vertical derivatives are iterated, and each entire finite-variation
component is retained as a coefficient. The coefficients are therefore
adapted processes, and the terms are iterated It\^o integrals relative
to a fixed continuous martingale. This permits a  formulation
without repeated horizontal differentiability, while retaining path
dependence inside the coefficients. Convergence is pathwise in
\cite[Section~3.1.5]{DTD} and in mean square here.  
The functional expansion of Dupire and Tissot-Daguette
\cite[Theorem~3.10]{DTD} assumes pathwise vertical differentiability, as well as horizontal differentiability of
the vertical derivatives, which excludes many stochastic functionals. By contrast, our expansion requires only  
{\it weak} vertical derivatives along the driving martingale $X$, with  
integrability requirements on the weak derivatives.
This distinction matters even for Gaussian martingales.
Remark~\ref{rem:horizontal-regularity} gives a Gaussian martingale
whose expansion is exact at first order, although no functional
representing it satisfies the differentiability assumptions of
\cite[Theorem~3.10]{DTD}.
Our
regularity assumptions can be verified directly from semimartingale
decompositions, without constructing a pathwise differentiable
functional representation or taking horizontal derivatives. The difference between the two expansions is further discussed in Remarks \ref{rem:horizontal-regularity} and \ref{rem:pathwise-analyticity}.

Cuchiero, Guo and Primavera \cite{CGP2025} develop expansions for
functionals of rough paths; here we consider functionals of continuous
martingales without    rough path enhancements.

Local controlled Taylor estimates under horizontal Lipschitz regularity were studied in  \cite[Proposition~3.2 and Theorem~4.1]{AC2026}, where compatible coefficient families are identified as successive vertical
derivatives. On a common regular functional domain, their hierarchy
corresponds to the processes $\grad^jY$, rather than to the coefficients
$\Hh\grad^jY$ used here. Our construction proceeds from exact
semimartingale decompositions under a given probability measure and uses
their uniqueness to identify the coefficients. 

\subsection{Outline}\label{sec:outline}
Section~\ref{sec:framework} recalls results from the functional It\^o
calculus, in particular the vertical derivative operator \cite{CF} and the
associated Sobolev spaces of semimartingales \cite{ContNotes}.
Section~\ref{sec:finite} establishes the expansion and the coefficient
isomorphism, at finite and at infinite order.
Section~\ref{sec:convergence} studies the convergence of the infinite
expansion: a Cauchy--Hadamard criterion, the exact remainder and the
radius of convergence for Gaussian martingales, and an example showing
that the criterion is sharp.
Section~\ref{sec:examples} develops explicit examples and compares the
semimartingale Sobolev spaces and Wiener chaos.
Section~\ref{sec:expansion-applications} gives applications to local
expansions on stopping intervals and to the approximation of martingale
representations.

\section{Framework and notation}\label{sec:framework}

The expansion acts on semimartingales $Y$ driven by a continuous martingale $X$:
$$ Y_t=   \int_0^t \nabla_X Y.dX + \Hh Y(t)$$
Its two basic components are the martingale integrand $\grad Y$, extracted by the weak vertical derivative $\grad$ and the   finite-variation process  $\Hh Y$.

\subsection{Functional It\^o calculus}
We recall some results from \cite{ContNotes}.
Fix $T>0$. Let $X_0=0$ and let $X$ be a real continuous square-integrable
martingale in its natural filtration $(\mathcal F_t)_{0\le t\le T}$.
Assume that $\mathcal F_0$ is trivial modulo null sets, that $X$ has the
predictable representation property, and that
\begin{equation}\label{eq:bracket}
 Q_t:=[X]_t=\int_0^t a_s\,ds,
 \qquad a_s>0\quad dt\,d\mathbb P\text{-a.e.},\quad
 Q_T\le 
B:=\|[X]_T\|_\infty<\infty
\end{equation}
where $a$ is predictable and $B >0$ is deterministic. Thus the
total quadratic variation is bounded. Additional  assumptions
on $a$ will be stated in individual examples when required.  

Let $\Lx$ be the Hilbert space of predictable integrands, modulo zero norm,
with
\[
 \norm{\phi}_{\Lx}^2=\E\int_0^T |\phi_t|^2\,d[X]_t.
\]
Let $\M$ denote the square-integrable martingales starting at zero, with
norm $\norm{M}_{\M}^2=\E|M_T|^2$. Write
\[
 (\J\phi)_t=\int_0^t\phi_s\,dX_s.
\]
Let $\A$ consist of the adapted absolutely continuous processes
$f_t=c+\int_0^t h_s\,ds$, where $c\in\R$ and $h$ is predictable, with
\[
 \norm{f}_{\A}^2=|c|^2+\E\int_0^T|h_s|^2\,ds<\infty.
\]
We use continuous versions for semimartingales and identify them up to
indistinguishability.

The semimartingale Sobolev space $ \Sn{1}$ and its graph norm are defined as
\begin{equation}\label{eq:sone}
 \begin{aligned}
 \Sn{1}&=\A\oplus\M,\qquad Y=\Hh Y+\J\grad Y,\\
 \norm{Y}_{1}^2&=\norm{\Hh Y}_{\A}^2+\norm{\grad Y}_{\Lx}^2.
 \end{aligned}
\end{equation}
Here $\grad Y$ is the unique integrand in the martingale part of $Y$, and
$\Hh Y$ is its initial value plus its finite-variation part. This is the
weak vertical derivative of \cite[Theorem~7.5.1 and Proposition~7.5.2]{ContNotes};
on the regular functional domain it agrees with the functional vertical
derivative. The representation property and It\^o isometry define these
operators under \eqref{eq:bracket}.
In particular,
\begin{equation}\label{eq:operators}
 \grad\J=\Id,\qquad \grad f=0\ (f\in\A),
 \qquad \Hh\J=0,\qquad \Hh f=f\ (f\in\A).
\end{equation}
We write $\drift Y=h$ if
$\Hh Y(t)=Y_0+\int_0^t h_s\,ds$. This is the total It\^o drift.
For $Y\in\Sn{2}$, the expression
$\mathcal D_XY=\drift Y-\tfrac12a\grad^2Y$ agrees with the weak horizontal
derivative on its domain \cite[Definition~7.5.4]{ContNotes}. An
$L^2(dt\,d\mathbb P)$ horizontal derivative additionally requires
$a\grad^2Y\in L^2(dt\,d\mathbb P)$, which does not follow from
\eqref{eq:bracket}. 

\subsection{Sobolev spaces associated with the vertical derivative}
 Shigekawa \cite{Shigekawa1980,Shigekawa2004} introduced Sobolev spaces of Wiener
functionals using iterated Malliavin derivatives. We use an analogous
construction for adapted functionals of a continuous martingale $X$,
defining semimartingale Sobolev spaces through the weak vertical derivative
$\nabla_X$ \cite{CF}, following   \cite[Theorem~7.5.3]{ContNotes}:
for $n\ge2$, these spaces are defined as
\begin{equation}\label{eq:graph}
 \begin{aligned}
 \Sn{n}=\{Y\in\Sn{1}:\grad Y\in\Sn{n-1}\},
\qquad \norm{Y}_{n}^2&=\sum_{k=0}^{n-1}\norm{\grad^kY}_{1}^2.
 \end{aligned}
\end{equation}
Elements of $\Sn{n}$ are It\^o processes with
continuous semimartingale representatives. Such a representative is unique
because $a>0$ almost everywhere. In particular, for $Y\in\Sn{n}$ the
derivatives of orders $0,\ldots,n-1$ have continuous representatives,
whereas $\grad^nY$ is only required to belong to $\Lx$.
 
Under \eqref{eq:bracket}, Lemma~\ref{lem:iterates} below gives a continuous
embedding $\Sn{1}\hookrightarrow\Lx$. Since $\Sn{1}$ is isometric to
$\A\oplus\Lx$, it is Hilbert; completeness at higher orders follows by
taking limits of successive derivatives in $\Sn{1}$ and identifying
adjacent limits in $\Lx$. These   estimates and \eqref{eq:operators}
give continuity of integration and differentiation between successive
spaces. 

The class $\Sn{n}$, which is the setting for our expansion, contains many processes  for which the pathwise functional expansions of  \cite{DTD} fail to apply, as the following remark shows.
\begin{remark}[Pathwise vs weak differentiability]
\label{rem:horizontal-regularity}
Consider an absolutely continuous function $h\in W^{1,2}(0,T)$  and consider
\[
  Y_t=\int_0^t h(s)\,dX_s .
\]
Then $\grad Y=h$ and $\grad^2Y=0$. Thus $Y\in\Sn{n}$ for every
$n\ge1$, and $Y$ has an exact first-order expansion.
Integration by parts gives $Y_t=F(t,X)$, where
\[
  F(t,\omega)
  =h(t)\omega(t)-\int_0^t h'(s)\omega(s)\,ds .
\]
The functional $F$ is constant under flat extension, so its horizontal
derivative is zero.  Its Dupire derivative is
$\nabla_\omega F(t,\omega)=h(t)$, and all higher pathwise derivatives
vanish. The mixed differentiability hypothesis in the pathwise Taylor
formula of Dupire and Tissot-Daguette \cite[Theorem~3.10]{DTD}
requires, in particular, horizontal differentiability of
$\nabla_\omega F$.

To see the restriction this imposes even for Gaussian martingales,
take $X=W$ and $h(t)=1+(t-\tau)_+^{3/4}$, with $0<\tau<T$.
  $h$ is continuous, bounded above and bounded away
from zero, and $h'\in L^2(0,T)$. The horizontal difference
quotient of $\nabla_\omega F$ at $\tau$ is
\[
  \frac{h(\tau+\varepsilon)-h(\tau)}{\varepsilon}
  =\varepsilon^{-1/4}.
\]
This obstruction holds for every representation of $Y$ in the
regularity class of the pathwise Taylor formula. Indeed, if $G$
were such a representation, the functional It\^o formula and
uniqueness of the Brownian integrand would give
$\nabla_\omega G(t,W)=h(t)$ for $dt\,d\mathbb P$-almost every
$(t,\omega)$. Continuity and full support of Wiener measure then
give $\nabla_\omega G(t,\mathbf 0)=h(t)$ for every $0<t<T$, where
$\mathbf 0$ denotes the constant zero path. Horizontal differentiation
along that path yields the same divergent quotient at $\tau$.
\end{remark}
\subsection{Estimates for iterated It\^o integrals}

\begin{lemma}[Bounds for iterated integration]\label{lem:iterates}
For $\phi\in\Lx$ and $m\ge1$, the iterates $\J^m\phi$ are
well defined and satisfy
\begin{equation}\label{eq:iterate-bound}
 \norm{\J^m\phi}_{\M}^2
 \le \frac{1}{(m-1)!}
       \E\int_0^T(B-Q_s)^{m-1}|\phi_s|^2\,dQ_s.
\end{equation}
Moreover, for $m\ge0$,
\begin{equation}\label{eq:integrand-bound}
 \norm{\J^m\phi}_{\Lx}
 \le \ell_m\norm{\phi}_{\Lx},
 \qquad \ell_m=\frac{B^{m/2}}{\sqrt{m!}}.
\end{equation}
There is a finite constant $e_{B,T}$ such that
$\norm{f}_{\Lx}\le e_{B,T}\norm{f}_{\A}$ for $f\in\A$.
\end{lemma}

\begin{proof}
For $\psi\in\Lx$ and an integer $r\ge1$, apply It\^o's formula to
$(B-Q)^r(\J\psi)^2$. Stop so that the stochastic integral has zero
expectation, discard the nonnegative terminal term, and pass to the limit
by monotone convergence. This yields
\[
 r\,\E\int_0^T(B-Q_s)^{r-1}|\J\psi_s|^2\,dQ_s
 \le \E\int_0^T(B-Q_s)^r|\psi_s|^2\,dQ_s.
\]
The case $r=1$ shows that $\J$ maps $\Lx$ into itself, so all iterates
exist. Repeated use of the inequality with $r=1,\ldots,m$ gives
\[
 \norm{\J^m\phi}_{\Lx}^2
 \le\frac{1}{m!}\E\int_0^T(B-Q_s)^m|\phi_s|^2\,dQ_s.
\]
This proves \eqref{eq:integrand-bound}; It\^o isometry then gives
\eqref{eq:iterate-bound}, including $m=1$. Finally,
\[
 \E\sup_{t\le T}|f_t|^2
 \le 2|c|^2+2T\E\int_0^T|h_s|^2\,ds
\]
and $\norm{f}_{\Lx}^2\le B\,\E\sup_{t\le T}|f_t|^2$ allow the choice
$e_{B,T}^2=2B\max\{1,T\}$.
\end{proof}
Delbaen and Tang \cite[Section~4]{DelbaenTang2010} relate the spectral
radius of the operator $N\mapsto\int_0^\cdot N_s\,dX_s$ on martingale
spaces to Kazamaki's quadratic critical exponent. Their criterion gives
spectral radius zero when $[X]_T$ is bounded. Lemma~\ref{lem:iterates}
gives the explicit weighted estimate \eqref{eq:iterate-bound} for each
integration order and each predictable initial integrand.
\section{Functional Taylor expansions}\label{sec:finite}

\subsection{Derivation of the expansion}
For $n\ge1$ and $Y\in\Sn{n}$, set
\begin{equation}\label{eq:coefficients}
 f_j(Y)=\Hh\grad^jY\quad(0\le j<n),
 \qquad \phi_n(Y)=\grad^nY.
\end{equation}
Thus
\[
 f_j(Y)_t=(\grad^jY)_0+
       \int_0^t\drift(\grad^jY)_s\,ds\in\A.
\]
Each coefficient is uniquely determined by the semimartingale
decomposition of a lower-order derivative.
For example, applying the first-order splitting twice gives
\[
 Y=\Hh Y+\J\Hh\grad Y+\J^2\grad^2Y.
\]
The finite-variation part of $\grad Y$ becomes the next coefficient,
while its martingale part supplies the next remainder. The following
theorem iterates this operation and specifies its domain.

\begin{theorem}[Functional Taylor expansion]\label{thm:finite}
For every $n\ge1$ and $Y\in\Sn{n}$,
\begin{equation}\label{eq:finite}
 Y=\sum_{j=0}^{n-1}\J^j \Hh\grad^jY+R_n(Y),
 \qquad R_n(Y)=\J^n\grad^nY.
\end{equation}
The identity holds indistinguishably and in $\Sn{n}$. Conversely, every
tuple $(f_0,\ldots,f_{n-1},\phi)\in(\A)^n\times\Lx$ defines an element
of $\Sn{n}$ by
\begin{equation}\label{eq:synthesis}
 Y=\sum_{j=0}^{n-1}\J^j f_j+\J^n\phi.
\end{equation}
This representation is unique, with $f_j=f_j(Y)$ and $\phi=\grad^nY$.
\end{theorem}

\begin{proof}
Apply \eqref{eq:sone} to $\grad^kY$, $0\le k<n$, and substitute
successively. This yields \eqref{eq:finite}.
For the converse, Lemma~\ref{lem:iterates} and \eqref{eq:operators} give
\begin{equation}\label{eq:derivative-iterates}
 \grad^k\J^j f=
 \begin{cases}
  \J^{j-k}f,&0\le k\le j,\\
  0,&k>j,
 \end{cases}
 \qquad f\in\A,
\end{equation}
and $\grad^k\J^n\phi=\J^{n-k}\phi$ for $0\le k\le n$.
Every derivative of order less than $n$ in \eqref{eq:synthesis} is
therefore in $\Sn{1}$, and the derivative of order $n$ belongs to $\Lx$.
Applying $\Hh\grad^k$ for $k<n$ to \eqref{eq:synthesis} recovers $f_k$:
the terms with $j<k$ vanish, the term $j=k$ gives $f_k$, and those with
$j>k$, including the remainder, are martingales.
Applying $\grad^n$ recovers $\phi$. This proves uniqueness and identifies
the terms in \eqref{eq:finite} as elements of $\Sn{n}$.
\end{proof}

For $j\ge1$, the term in \eqref{eq:finite} is the chronological integral
\[
 (\J^jf_j(Y))_t
 =\int_{0<t_1<\cdots<t_j<t}
      f_j(Y)_{t_1}\,dX_{t_1}\cdots dX_{t_j}.
\]

\subsection{Coefficient isomorphism and orthogonal decomposition}
\label{sec:geometry}
Equip $ \mathcal E_n=(\A)^n\oplus\Lx $
with its product Hilbert norm \cite{ContNotes}. Define the coefficient map
\[
 C_nY=(f_0(Y),\ldots,f_{n-1}(Y),\grad^nY)
\]
and the coefficient norm and inner product by
\begin{align}
 \norm{Y}_{*,n}^2
 &=\sum_{j=0}^{n-1}\norm{f_j(Y)}_{\A}^2
       +\norm{\grad^nY}_{\Lx}^2,\label{eq:star}\\
 \inner{Y}{Z}_{*,n}
 &=\sum_{j=0}^{n-1}\inner{f_j(Y)}{f_j(Z)}_{\A}
       +\inner{\grad^nY}{\grad^nZ}_{\Lx}.\notag
\end{align}

\begin{theorem}[Coefficient isomorphism and decomposition]\label{thm:geometry}
The map $C_n:\Sn{n}\to\mathcal E_n$ is a bounded linear bijection,
with inverse \eqref{eq:synthesis}. There is a finite constant $C_{B,T}$,
independent of $n$, such that
\begin{equation}\label{eq:equivalence}
 \norm{Y}_{*,n}^2\le\norm{Y}_n^2
       \le C_{B,T}\norm{Y}_{*,n}^2.
\end{equation}
Consequently $(\Sn{n},\inner{\cdot}{\cdot}_{*,n})$ is a Hilbert space.
With
\[
 \mathcal J_j=\J^j\A\quad(0\le j<n),
 \qquad \mathcal R_n=\J^n\Lx,
\]
it has the orthogonal decomposition
\begin{equation}\label{eq:orthogonal}
 (\Sn{n},\inner{\cdot}{\cdot}_{*,n})
 =\mathcal J_0\mathbin{\oplus_{\perp}}\cdots
  \mathbin{\oplus_{\perp}}\mathcal J_{n-1}
  \mathbin{\oplus_{\perp}}\mathcal R_n.
\end{equation}
The associated projections are $P_j=\J^j\Hh\grad^j$, $j<n$, and
$Q_n=\J^n\grad^n$.
\end{theorem}

\begin{proof}
Theorem~\ref{thm:finite} proves bijectivity and the inverse formula.
Expanding \eqref{eq:graph} using \eqref{eq:sone} gives the exact identity
\begin{equation}\label{eq:graph-star}
 \norm{Y}_n^2=\norm{Y}_{*,n}^2+
             \sum_{k=1}^{n-1}\norm{\grad^kY}_{\Lx}^2.
\end{equation}
This proves the first inequality and continuity of $C_n$.

For the other inequality, put $d=\max\{1,e_{B,T}\}$ and
$L_B=\sum_{m\ge0}\ell_m<\infty$, where $\ell_m$ is as in
\eqref{eq:integrand-bound}. If $C_nY=(f_0,\ldots,f_{n-1},\phi)$,
set $b_j=\norm{f_j}_{\A}$ for $j<n$ and $b_n=\norm{\phi}_{\Lx}$.
Differentiating \eqref{eq:synthesis} and using Lemma~\ref{lem:iterates}
gives, for $1\le k<n$,
\[
 \norm{\grad^kY}_{\Lx}
 \le d\sum_{j=k}^{n}\ell_{j-k}b_j.
\]
Extend the finite sequence $b$ by zero. The $\ell^1$--$\ell^2$
convolution inequality, after reversing its index, yields
\[
 \sum_{k=1}^{n-1}\norm{\grad^kY}_{\Lx}^2
 \le d^2L_B^2\sum_{j=0}^{n}b_j^2.
\]
Together with \eqref{eq:graph-star}, this proves \eqref{eq:equivalence}
with $C_{B,T}=1+d^2L_B^2$. It also proves continuity of the inverse.
By definition $C_n$ is an isometry for the coefficient norm. The
spaces in \eqref{eq:orthogonal} are exactly the inverse images of the
individual coordinate spaces of $\mathcal E_n$. They are therefore
closed and mutually orthogonal, and coordinate projections give the
displayed operators.
\end{proof}

The coordinate projections satisfy the Pythagorean identity
\begin{equation}\label{eq:parseval}
 \norm{Y}_{*,n}^2
 =\sum_{j=0}^{n-1}\norm{P_jY}_{*,n}^2+\norm{Q_nY}_{*,n}^2,
 \qquad \norm{Q_nY}_{*,n}=\norm{\grad^nY}_{\Lx}.
\end{equation}
The partial sum $\sum_{j<n}P_jY$ is the best approximation to $Y$ in
$\bigoplus_{j<n}\mathcal J_j$ for the coefficient norm. For the martingale
in Example~\ref{ex:quadratic-functional}, take $\lambda=1/2$ and $T=1$.
Evaluating \eqref{eq:exact-remainder} with $X=W$, $k=0$ and $t=T$ gives
the following terminal mean-square errors, rounded to four decimal places.
\[
\begin{array}{c|cccc}
 n & 1 & 2 & 3 & 4 \\
 \hline
 \E|R_n(T)|^2 & 0.0295 & 0.0961 & 0.0162 & 0.0408
\end{array}
\]
At orders two and four, the preceding partial sum has a smaller terminal
mean-square error and belongs to the same approximation space as the
new partial sum.

\subsection{The coefficient isomorphism at infinite order}
\label{subsec:infinite-order}

The constant $C_{B,T}$ in Theorem~\ref{thm:geometry} does not depend on $n$.
For processes whose successive derivatives grow at most geometrically, the
truncation order can therefore be removed. Let
$\Sn{\infty}=\bigcap_{n\ge1}\Sn{n}$. Recall $\ell_m$ from
\eqref{eq:integrand-bound}, the constant $e_{B,T}$ of
Lemma~\ref{lem:iterates}, and $d=\max\{1,e_{B,T}\}$,
$L_B=\sum_{m\ge0}\ell_m$ from the proof of Theorem~\ref{thm:geometry}.

\begin{definition}[Weighted spaces of infinite order]\label{def:infinite-order}
Let $\alpha>0$. Let $\mathcal E_{\infty,\alpha}$ be the Hilbert space of
sequences $f=(f_j)_{j\ge0}$ in $\A$ with
\[
 \norm{f}_{\mathcal E_{\infty,\alpha}}^2
 =\sum_{j\ge0}\alpha^j\norm{f_j}_{\A}^2<\infty .
\]
For $Y\in\Sn{\infty}$, with $f_j(Y)=\Hh\grad^jY$ as in
\eqref{eq:coefficients}, set
\[
 \norm{Y}_{\infty,\alpha}^2=\sum_{k\ge0}\alpha^k\norm{\grad^kY}_{1}^2,
 \qquad
 \norm{Y}_{*,\infty,\alpha}^2=\sum_{j\ge0}\alpha^j\norm{f_j(Y)}_{\A}^2,
 \qquad
 C_\infty Y=(f_j(Y))_{j\ge0},
\]
and let
\[
 \mathcal S^{\infty,2}_\alpha(X)
 =\{Y\in\Sn{\infty}:\norm{Y}_{\infty,\alpha}<\infty\}.
\]
Finally put
\[
 L_{B,\alpha}=\sum_{m\ge0}\ell_m\alpha^{-m/2}
 =\sum_{m\ge0}\frac{(B/\alpha)^{m/2}}{\sqrt{m!}}<\infty ,
\]
so that $L_{B,1}=L_B$.
\end{definition}
Expanding with \eqref{eq:sone}, as for \eqref{eq:graph-star}, gives
\begin{equation}\label{eq:graph-star-infinite}
 \norm{Y}_{\infty,\alpha}^2=\norm{Y}_{*,\infty,\alpha}^2
 +\sum_{k\ge1}\alpha^{k-1}\norm{\grad^kY}_{\Lx}^2 .
\end{equation}

\begin{lemma}[Summation of coefficient sequences]\label{lem:coefficient-series}
Let $\alpha>0$ and $f\in\mathcal E_{\infty,\alpha}$. For every $k\ge0$ the
series $\sum_{j\ge k}\J^{j-k}f_j$ converges absolutely in $\Sn{1}$. Denote
its sum by $Z_k$ and put $Y=Z_0$. Then $Y\in\Sn{\infty}$,
\[
 \grad^kY=Z_k,\qquad \Hh\grad^kY=f_k\qquad(k\ge0),
\]
the partial sums $\sum_{j\le N}\J^jf_j$ converge to $Y$ in $\Sn{m}$ for
every $m\ge1$, and
\begin{equation}\label{eq:weighted-derivative-bound}
 \sum_{k\ge0}\alpha^k\norm{\grad^kY}_{\Lx}^2
 \le d^2L_{B,\alpha}^2\norm{f}_{\mathcal E_{\infty,\alpha}}^2 .
\end{equation}
\end{lemma}

\begin{proof}
Write $b_j=\norm{f_j}_{\A}$ and let $g\in\A$. By
Lemma~\ref{lem:iterates},
$\norm{\J^ig}_{\Lx}\le\ell_i\,e_{B,T}\norm{g}_{\A}$ for $i\ge0$. For
$i\ge1$ the process $\J^ig$ belongs to $\M$, so \eqref{eq:sone} and
\eqref{eq:operators} give
\begin{equation}\label{eq:iterate-graph-norm}
 \norm{\J^ig}_{1}=\norm{\J^{i-1}g}_{\Lx}
 \le e_{B,T}\,\ell_{i-1}\norm{g}_{\A},
 \qquad \norm{g}_{1}=\norm{g}_{\A}.
\end{equation}
By the Cauchy--Schwarz inequality and
$\sum_{m\ge0}\ell_m^2\alpha^{-m}=e^{B/\alpha}$,
\[
 \sum_{j>k}\ell_{j-k-1}b_j
 =\sum_{j>k}\big(\ell_{j-k-1}\alpha^{-j/2}\big)\big(\alpha^{j/2}b_j\big)
 \le\alpha^{-(k+1)/2}e^{B/(2\alpha)}
     \norm{f}_{\mathcal E_{\infty,\alpha}}<\infty .
\]
With \eqref{eq:iterate-graph-norm} this gives absolute convergence of
$\sum_{j\ge k}\J^{j-k}f_j$ in $\Sn{1}$.

Let $Y^N=\sum_{j\le N}\J^jf_j$. By Theorem~\ref{thm:finite},
$Y^N\in\Sn{n}$ for every $n$, and \eqref{eq:derivative-iterates} gives
$\grad^kY^N=\sum_{k\le j\le N}\J^{j-k}f_j\to Z_k$ in $\Sn{1}$ as
$N\to\infty$, for each $k$. The map $\grad:\Sn{1}\to\Lx$ and the embedding
$\Sn{1}\hookrightarrow\Lx$ are continuous. Hence
$\grad^{k+1}Y^N=\grad(\grad^kY^N)$ converges in $\Lx$ both to $\grad Z_k$
and to $Z_{k+1}$. Thus $\grad Z_k=Z_{k+1}\in\Sn{1}$ for all $k$, and by
induction $Z_0\in\Sn{n}$ for every $n$, with $\grad^kZ_0=Z_k$. By
\eqref{eq:graph},
$\norm{Y-Y^N}_m^2=\sum_{k<m}\norm{Z_k-\grad^kY^N}_{1}^2\to0$. Since
$\Hh:\Sn{1}\to\A$ is continuous, vanishes on $\M$ and is the identity on
$\A$, we get $\Hh\grad^kY=\Hh Z_k=f_k$.

Finally, the series for $Z_k=\grad^kY$ also converges in $\Lx$, so the
first bound of this proof gives
\[
 \alpha^{k/2}\norm{\grad^kY}_{\Lx}
 \le d\sum_{m\ge0}\big(\ell_m\alpha^{-m/2}\big)
     \big(\alpha^{(k+m)/2}b_{k+m}\big).
\]
Minkowski's inequality in $\ell^2$ over the index $k$ yields
\[
 \Big(\sum_{k\ge0}\alpha^k\norm{\grad^kY}_{\Lx}^2\Big)^{1/2}
 \le d\sum_{m\ge0}\ell_m\alpha^{-m/2}
     \Big(\sum_{k\ge0}\alpha^{k+m}b_{k+m}^2\Big)^{1/2}
 \le d\,L_{B,\alpha}\norm{f}_{\mathcal E_{\infty,\alpha}},
\]
which is \eqref{eq:weighted-derivative-bound}.
\end{proof}

\begin{theorem}[Coefficient isomorphism at infinite order]
\label{thm:geometry-infinite}
Let $\alpha>0$.
\begin{enumerate}[label=\textup{(\roman*)},ref=\textup{(\roman*)}]
\item\label{it:infinite-bijection}
The map $C_\infty:\mathcal S^{\infty,2}_\alpha(X)\to\mathcal E_{\infty,\alpha}$
is a linear bijection, with inverse $f\mapsto\sum_{j\ge0}\J^jf_j$, and
\begin{equation}\label{eq:equivalence-infinite}
 \norm{Y}_{*,\infty,\alpha}^2\le\norm{Y}_{\infty,\alpha}^2
 \le\Big(1+\frac{d^2L_{B,\alpha}^2}{\alpha}\Big)
    \norm{Y}_{*,\infty,\alpha}^2,
 \qquad Y\in\mathcal S^{\infty,2}_\alpha(X).
\end{equation}
In particular $\mathcal S^{\infty,2}_\alpha(X)$ is a Hilbert space for
either norm.
\item\label{it:infinite-series}
For $Y\in\mathcal S^{\infty,2}_\alpha(X)$ the remainders
$R_n(Y)=\J^n\grad^nY$ satisfy $\norm{R_n(Y)}_{\infty,\alpha}\to0$. Hence
the expansion \eqref{eq:series} holds in $\mathcal S^{\infty,2}_\alpha(X)$,
and therefore in $\Sn{m}$ for every $m\ge1$.
\item\label{it:infinite-orthogonal}
Let $\mathcal J_j=\J^j\A$ and
$\inner{Y}{Z}_{*,\infty,\alpha}
 =\sum_{j\ge0}\alpha^j\inner{f_j(Y)}{f_j(Z)}_{\A}$.
In $(\mathcal S^{\infty,2}_\alpha(X),\inner{\cdot}{\cdot}_{*,\infty,\alpha})$
the subspaces $\mathcal J_j$, $j\ge0$, are closed and mutually orthogonal,
their algebraic sum is dense, the orthogonal projection onto
$\mathcal J_j$ is $P_j=\J^j\Hh\grad^j$, and
\[
 \norm{Y}_{*,\infty,\alpha}^2
 =\sum_{j\ge0}\norm{P_jY}_{*,\infty,\alpha}^2 .
\]
\item\label{it:infinite-union}
The union of these spaces is the class of geometric growth:
\begin{align*}
 \bigcup_{\alpha>0}\mathcal S^{\infty,2}_\alpha(X)
 &=\Big\{Y\in\Sn{\infty}:
    \limsup_{k\to\infty}\norm{\grad^kY}_{1}^{1/k}<\infty\Big\}\\
 &=\Big\{\sum_{j\ge0}\J^jf_j:\ f_j\in\A,\
    \limsup_{j\to\infty}\norm{f_j}_{\A}^{1/j}<\infty\Big\}.
\end{align*}
\end{enumerate}
\end{theorem}

\begin{proof}
\ref{it:infinite-bijection} The map $C_\infty$ is linear, and
\eqref{eq:graph-star-infinite} gives the first inequality in
\eqref{eq:equivalence-infinite}. So $C_\infty$ maps
$\mathcal S^{\infty,2}_\alpha(X)$ into $\mathcal E_{\infty,\alpha}$.

Let $Y\in\mathcal S^{\infty,2}_\alpha(X)$, put $f=C_\infty Y$, and let
$\widetilde Y$ be the sum of $\sum_{j\ge0}\J^jf_j$ given by
Lemma~\ref{lem:coefficient-series}. By Theorem~\ref{thm:finite},
$Y-\sum_{j<n}\J^jf_j=\J^n\grad^nY$. By Lemma~\ref{lem:iterates} and
\eqref{eq:graph-star-infinite},
\[
 \norm{\J^n\grad^nY}_{1}^2=\norm{\J^{n-1}\grad^nY}_{\Lx}^2
 \le\ell_{n-1}^2\norm{\grad^nY}_{\Lx}^2
 \le\frac{(B/\alpha)^{n-1}}{(n-1)!}\norm{Y}_{\infty,\alpha}^2
 \longrightarrow0 .
\]
So the partial sums converge in $\Sn{1}$ to $Y$, and also to
$\widetilde Y$. Hence $Y=\widetilde Y$. In particular $C_\infty$ is
injective, and \eqref{eq:graph-star-infinite} with
\eqref{eq:weighted-derivative-bound} gives
\[
 \norm{Y}_{\infty,\alpha}^2-\norm{Y}_{*,\infty,\alpha}^2
 =\frac1\alpha\sum_{k\ge1}\alpha^k\norm{\grad^kY}_{\Lx}^2
 \le\frac{d^2L_{B,\alpha}^2}{\alpha}
    \norm{f}_{\mathcal E_{\infty,\alpha}}^2 ,
\]
which is the second inequality in \eqref{eq:equivalence-infinite}.

Conversely, let $f\in\mathcal E_{\infty,\alpha}$ and let $Y$ be given by
Lemma~\ref{lem:coefficient-series}. Then $Y\in\Sn{\infty}$,
$C_\infty Y=f$, and $\norm{Y}_{\infty,\alpha}<\infty$ by
\eqref{eq:graph-star-infinite} and \eqref{eq:weighted-derivative-bound}.
So $C_\infty$ is onto. It is an isometry from
$(\mathcal S^{\infty,2}_\alpha(X),\norm{\cdot}_{*,\infty,\alpha})$ onto
the Hilbert space $\mathcal E_{\infty,\alpha}$, and completeness for
$\norm{\cdot}_{\infty,\alpha}$ follows from
\eqref{eq:equivalence-infinite}.

\ref{it:infinite-series} Each $\J^jf_j$ belongs to
$\mathcal S^{\infty,2}_\alpha(X)$, and $C_\infty(\J^jf_j)$ has $f_j$ in
position $j$ and zero elsewhere. By linearity,
$C_\infty R_n(Y)=(0,\ldots,0,f_n,f_{n+1},\ldots)$, so
\eqref{eq:equivalence-infinite} gives
\[
 \norm{R_n(Y)}_{\infty,\alpha}^2
 \le\Big(1+\frac{d^2L_{B,\alpha}^2}{\alpha}\Big)
    \sum_{j\ge n}\alpha^j\norm{f_j}_{\A}^2\longrightarrow0 .
\]
Convergence in $\Sn{m}$ follows from
$\norm{Z}_m^2\le\max\{1,\alpha^{-(m-1)}\}\norm{Z}_{\infty,\alpha}^2$.

\ref{it:infinite-orthogonal} The space $\mathcal J_j$ is the inverse image
under $C_\infty$ of the $j$-th coordinate subspace of
$\mathcal E_{\infty,\alpha}$.

\ref{it:infinite-union} If $Y\in\mathcal S^{\infty,2}_\alpha(X)$, then
$\alpha^k\norm{\grad^kY}_{1}^2\le\norm{Y}_{\infty,\alpha}^2$ and
$\alpha^j\norm{f_j(Y)}_{\A}^2\le\norm{Y}_{\infty,\alpha}^2$, so both upper
limits are at most $\alpha^{-1/2}$. Conversely, if
$\limsup_k\norm{\grad^kY}_{1}^{1/k}=c<\infty$, then
$\norm{Y}_{\infty,\alpha}<\infty$ whenever $\alpha c^2<1$. If
$\limsup_j\norm{f_j}_{\A}^{1/j}=c<\infty$, then
$f\in\mathcal E_{\infty,\alpha}$ whenever $\alpha c^2<1$, and
$\sum_{j\ge0}\J^jf_j\in\mathcal S^{\infty,2}_\alpha(X)$ by
\ref{it:infinite-bijection}.
\end{proof}

\begin{remark}\label{rem:geometry-infinite}
\begin{enumerate}[label=\textup{(\alph*)},ref=\textup{(\alph*)}]
\item For $\alpha=1$ the constant in \eqref{eq:equivalence-infinite} is the
constant $C_{B,T}=1+d^2L_B^2$ of Theorem~\ref{thm:geometry}. In contrast
with \eqref{eq:orthogonal}, the decomposition in
Theorem~\ref{thm:geometry-infinite}\ref{it:infinite-orthogonal} has no
remainder space and involves no truncation order. The subspaces
$\mathcal J_j$ do not depend on $\alpha$; only the weights do:
$\inner{\J^jf}{\J^jg}_{*,\infty,\alpha}=\alpha^j\inner{f}{g}_{\A}$.
\item\label{it:infinite-exponential}
The spaces $\mathcal S^{\infty,2}_\alpha(X)$ decrease as $\alpha$
increases, and the weight is needed: by
Example~\ref{ex:stochastic-exponential}, the stochastic exponential
$\exp(\lambda X-\tfrac12\lambda^2[X])$ belongs to
$\mathcal S^{\infty,2}_\alpha(X)$ if and only if $\alpha\lambda^2<1$.
\item If $Y\in\mathcal S^{\infty,2}_\alpha(X)$ for some $\alpha>0$, then
$\norm{\grad^nY}_{\Lx}^2\le\alpha^{-(n-1)}\norm{Y}_{\infty,\alpha}^2$ by
\eqref{eq:graph-star-infinite}, so the growth rate $\Lambda(Y)$ of
Definition~\ref{def:growth-rate} is zero. The martingale $M$ of
Proposition~\ref{prop:smooth-vs-analytic} has $\Lambda(M)=q_0>0$ by
Proposition~\ref{prop:sharpness} and therefore lies in none of these
spaces. Factorial growth is treated in
Section~\ref{subsec:cauchy-hadamard}.
\end{enumerate}
\end{remark}

\section{Strong convergence of the expansion}\label{sec:convergence}

The expansion \eqref{eq:finite} does not necessarily converge as its
order increases, as Proposition~\ref{prop:smooth-vs-analytic} shows.
We first give a sufficient condition for strong convergence.
Section~\ref{subsec:cauchy-hadamard} states it as a growth condition on
successive derivatives, Section~\ref{subsec:exact-remainder} gives a
necessary and sufficient condition when the quadratic variation is
deterministic, and Section~\ref{subsec:quadratic-threshold} shows that the
growth condition is sharp. Recall $\Sn{\infty}=\bigcap_{n\ge1}\Sn{n}$.
\begin{corollary}[Convergence of the expansion]\label{cor:convergence}
If $Y\in\Sn{\infty}$ and
\begin{equation}\label{eq:growth}
 \frac{\|[X]_T\|_{\infty}^{n-1}}{(n-1)!}\norm{\grad^nY}_{\Lx}^2
 \longrightarrow0,
\end{equation}
then the remainder 
$R_n=Y-\sum_{j=0}^{n-1}\J^j\Hh\grad^jY$  in \eqref{eq:finite} satisfies
\[
 \norm{R_n}_1\longrightarrow0,
 \qquad
 \E\!\left[\sup_{0\le t\le T}|R_n(t)|^2\right]\longrightarrow0
\]
and 
\begin{equation}\label{eq:series}
 Y=\sum_{j=0}^{\infty}\J^j\Hh\grad^jY
\end{equation}
in $\Sn{1}$.
\end{corollary}

\begin{proof} 
The remainder is the martingale $R_n(Y)=\J^n\grad^nY$. Denoting $B= \|[X]_T\|_{\infty}$,
\begin{equation}\label{eq:remainder}
 \norm{R_n(Y)}_1^2=\E|R_n(Y)_T|^2
 \le\frac{B^{n-1}}{(n-1)!}\norm{\grad^nY}_{\Lx}^2
\end{equation}
by Lemma~\ref{lem:iterates}. Doob's inequality bounds its expected
squared path supremum by four times the right-hand side.
\end{proof}

Under the conclusion of Corollary~\ref{cor:convergence}, applying the
continuous map
$\grad:\Sn{1}\to\Lx$ also gives
\[
 \grad Y=\sum_{j=0}^{\infty}\J^j\Hh\grad^{j+1}Y
 \quad\text{in }\Lx.
\]

\subsection{A Cauchy--Hadamard criterion}\label{subsec:cauchy-hadamard}

\begin{definition}[Factorial growth rate]\label{def:growth-rate}
For $Y\in\Sn{\infty}$ let
\[
 \Lambda(Y)=\limsup_{n\to\infty}
 \bigg(\frac{\norm{\grad^nY}_{\Lx}^2}{n!}\bigg)^{1/n}\in[0,\infty].
\]
\end{definition}

\begin{theorem}[Cauchy--Hadamard criterion]\label{thm:cauchy-hadamard}
Let $Y\in\Sn{\infty}$ and $L>0$ satisfy
$$\Lambda(Y)< L^2<\frac{1}{\|[X]_T\|_\infty}.$$ Then
$C_L=\sup_{n\ge1}\norm{\grad^nY}_{\Lx}^2/(n!\,L^{2n})$ is finite and, for
all $m\ge1$ and $n\ge m$,
\begin{equation}\label{eq:cauchy-hadamard-rate}
 \norm{R_n(Y)}_m^2\le C_L\,m\max\{1,\|[X]_T\|_\infty^{-m}\}\,n^m\,(\|[X]_T\|_\infty L^2)^n .
\end{equation}
Consequently $\norm{R_n(Y)}_m\to0$ for every $m\ge1$,
$\E\sup_{t\le T}|R_n(Y)_t|^2\to0$, and the expansion \eqref{eq:series}
holds in $\Sn{m}$ for every $m\ge1$.
\end{theorem}

\begin{proof} Let $B=\|[X]_T\|_\infty$.
Since $L^2>\Lambda(Y)$ and every $\norm{\grad^nY}_{\Lx}$ is finite,
$C_L<\infty$. For $n\ge m$, all derivatives of $R_n(Y)$ of order less
than $m$ are martingales starting at zero. Hence, by \eqref{eq:graph},
\eqref{eq:sone}, It\^o isometry and Lemma~\ref{lem:iterates},
\begin{equation}\label{eq:remainder-higher}
 \norm{R_n(Y)}_m^2
 =\sum_{k=0}^{m-1}\norm{\J^{n-k}\grad^nY}_{\M}^2
 \le\norm{\grad^nY}_{\Lx}^2
      \sum_{k=0}^{m-1}\frac{B^{n-k-1}}{(n-k-1)!}.
\end{equation}
By the definition of $C_L$, the right-hand side is at most
\[
 C_L\,(BL^2)^n\sum_{k=0}^{m-1}\frac{n!}{(n-k-1)!}\,B^{-(k+1)} .
\]
Since $n!/(n-k-1)!\le n^{k+1}\le n^m$ and
$B^{-(k+1)}\le\max\{1,B^{-m}\}$ for $k<m$, this is
\eqref{eq:cauchy-hadamard-rate}. The right-hand side tends to zero because
$BL^2<1$. The bound on the supremum is Doob's inequality for the
martingale $R_n(Y)$.
\end{proof}

\begin{remark}\label{rem:cauchy-hadamard}
\begin{enumerate}[label=\textup{(\alph*)},ref=\textup{(\alph*)}]
\item\label{it:ch-geometric}
Geometric growth $\norm{\grad^nY}_{\Lx}\le CR^n$, for constants
$C,R<\infty$, gives $\Lambda(Y)=0$. Theorem~\ref{thm:cauchy-hadamard} then
applies for any value of $\|[X]_T\|_\infty$, and the expansion converges in $\Sn{m}$ for every
$m\ge1$. The condition $\|[X]_T\|_\infty\,\Lambda(Y)<1$ implies \eqref{eq:growth}.
\item\label{it:ch-pointwise}
If $|\grad^nY|\le CL^n\sqrt{n!}$ holds $dQ\,d\mathbb P$-almost everywhere
for deterministic $C,L>0$, as in
Section~\ref{subsec:local-quadratic-variation}, then
$\norm{\grad^nY}_{\Lx}^2\le  \|[X]_T\|_\infty{} C^2L^{2n}n!$ and therefore
$\Lambda(Y)\le L^2$.
\item Proposition~\ref{prop:sharpness} shows that the constant $1$ in the
condition $\|[X]_T\|_\infty{}\,\Lambda(Y)<1$ cannot be improved.
\end{enumerate}
\end{remark}
\begin{remark}[Comparison with the pathwise Taylor expansion]
\label{rem:pathwise-analyticity}
The key difference between the expansion \eqref{eq:series} and the
pathwise functional expansion of \cite{DTD} is that the latter relies on iterating the Dupire vertical derivative
$\nabla_\omega$ and horizontal derivative $\mathcal D$, which act on
regular non-anticipative functionals 
\cite{CF10,Dupire2019}, whereas our expansion \eqref{eq:series} iterates the {\it weak} vertical derivative
$\grad$, which acts on semimartingales \cite{CF}: it is defined for every semimartingale
in $\Sn{1}$ and does not require a functional representation: the process
need only be defined outside a null set.

The processes discussed in Remark \ref{rem:horizontal-regularity} and Example~\ref{ex:barrier} are
covered by our expansion, although they fail to satisfy the  regularity required for the pathwise functional expansion.
In Remark \ref{rem:horizontal-regularity}  the expansion is exact at first order, although no
functional representative of the process has the differentiability properties
required by the pathwise Taylor formula: the horizontal derivative
of the pathwise (Dupire) derivative fails to exist at $\tau$ along the zero path.
In Example~\ref{ex:barrier} the obstruction is continuity in the path variable,
owing to the indicator of a barrier event.
Conversely, convergence in \cite{DTD} is pathwise, and for Lipschitz
perturbations it allows, on small balls, functional derivatives of order
$K$ of size $C^KK!$
\cite[Definition~3.15 and Proposition~3.16]{DTD}. For a martingale
driver, Theorem~\ref{thm:cauchy-hadamard} gives convergence in mean
square and allows $\grad^nY$ of size $L^n\sqrt{n!}$, a threshold
which is sharp by Proposition~\ref{prop:sharpness}. For paths of finite
quadratic variation, such as Brownian paths, the pathwise estimate of
\cite[Proposition~3.14]{DTD}  requires a short
time interval.
\end{remark}
\subsection{Gaussian martingales: exact remainder and radius of convergence}
\label{subsec:exact-remainder}

We now consider the case where $X_t=\int_0^t\sigma(s)\,dW_s$ is a Gaussian martingale with
$\sigma$ deterministic, $\sigma >0$ almost everywhere and
$\int_0^T\sigma(s)^2\,ds<\infty$. The
quadratic variation $Q=[X]$ is deterministic so $B=\|[X]_T\|_{\infty}=Q_T$
in \eqref{eq:bracket}.  

\begin{lemma}[Iterated isometry]\label{lem:iterated-isometry}
For $\phi\in\Lx$, $m\ge1$
and $t\in[0,T]$,
\begin{equation}\label{eq:iterated-isometry}
 \E|(\J^m\phi)_t|^2
 =\frac{1}{(m-1)!}\int_0^t(Q_t-Q_s)^{m-1}\,\E|\phi_s|^2\,dQ_s .
\end{equation}
In particular, \eqref{eq:iterate-bound} holds with equality when $B=Q_T$.
\end{lemma}

\begin{proof}
The integrand $\phi$ is predictable, hence jointly measurable, and $Q$ is
deterministic. For $m=1$, It\^o isometry and Tonelli's theorem give
$\E|(\J\phi)_t|^2=\E\int_0^t|\phi_s|^2\,dQ_s
 =\int_0^t\E|\phi_s|^2\,dQ_s$.
Let $m\ge2$ and assume \eqref{eq:iterated-isometry} for $m-1$. By
Lemma~\ref{lem:iterates}, $\psi=\J^{m-1}\phi\in\Lx$. The case $m=1$
applied to $\psi$, the induction hypothesis and Tonelli's theorem give
\begin{align*}
 \E|(\J^m\phi)_t|^2
 &=\int_0^t\E|\psi_s|^2\,dQ_s
  =\frac{1}{(m-2)!}\int_0^t\!\!\int_0^s(Q_s-Q_u)^{m-2}\,
     \E|\phi_u|^2\,dQ_u\,dQ_s\\
 &=\frac{1}{(m-2)!}\int_0^t\E|\phi_u|^2
     \Big(\int_u^t(Q_s-Q_u)^{m-2}\,dQ_s\Big)\,dQ_u .
\end{align*}
Since $Q$ is continuous and nondecreasing, the inner integral equals
$(Q_t-Q_u)^{m-1}/(m-1)$.
\end{proof}

\begin{theorem}[Exact remainder]\label{thm:exact-remainder}
Let  $n\ge1$ and
$Y\in\Sn{n}$. For $0\le k<n$ and $t\in[0,T]$,
\begin{equation}\label{eq:exact-remainder}
 \E|(\grad^kR_n(Y))_t|^2
 =\frac{1}{(n-k-1)!}\int_0^t(Q_t-Q_s)^{n-k-1}\,
    \E|\grad^nY_s|^2\,dQ_s ,
\end{equation}
and, for $1\le m\le n$,
\begin{equation}\label{eq:exact-remainder-norm}
 \norm{R_n(Y)}_m^2
 =\sum_{k=0}^{m-1}\frac{1}{(n-k-1)!}\int_0^T(Q_T-Q_s)^{n-k-1}\,
    \E|\grad^nY_s|^2\,dQ_s .
\end{equation}
\end{theorem}

\begin{proof}
By \eqref{eq:operators}, $\grad^kR_n(Y)=\J^{n-k}\grad^nY$ for $k\le n$,
so \eqref{eq:exact-remainder} is Lemma~\ref{lem:iterated-isometry} with
$m=n-k$ and $\phi=\grad^nY$. For $k<m\le n$ the process $\grad^kR_n(Y)$
belongs to $\M$. Hence $\Hh\grad^kR_n(Y)=0$ and, by \eqref{eq:sone} and
It\^o isometry,
\[
 \norm{\grad^kR_n(Y)}_{1}^2=\norm{\J^{n-k-1}\grad^nY}_{\Lx}^2
 =\E|(\J^{n-k}\grad^nY)_T|^2 .
\]
Summing over $k<m$ according to \eqref{eq:graph} and using
\eqref{eq:exact-remainder} at $t=T$ gives
\eqref{eq:exact-remainder-norm}.
\end{proof}

\begin{corollary}[Characterization of convergence]
\label{cor:characterization}
Let  $Y\in\Sn{\infty}$ and
put
\[
 \varepsilon_n(t)=\E|R_n(Y)_t|^2
 =\frac{1}{(n-1)!}\int_0^t(Q_t-Q_s)^{n-1}\,\E|\grad^nY_s|^2\,dQ_s .
\]
\begin{enumerate}[label=\textup{(\roman*)},ref=\textup{(\roman*)}]
\item\label{it:char-criterion}
Let $m\ge1$. Then $\norm{R_n(Y)}_m\to0$ if and only if
\[
 \frac{1}{(n-k-1)!}\int_0^T(Q_T-Q_s)^{n-k-1}\,\E|\grad^nY_s|^2\,dQ_s
 \longrightarrow0\qquad\text{for each }0\le k<m .
\]
In particular, the expansion \eqref{eq:series} holds in $\Sn{1}$ if and
only if $\varepsilon_n(T)\to0$.
\item\label{it:char-interval}
Each $\varepsilon_n$ is nondecreasing. Hence
$\I(Y)=\{t\in[0,T]:\varepsilon_n(t)\to0\}$ is an interval containing $0$,
and $\E\sup_{s\le t}|R_n(Y)_s|^2\le4\varepsilon_n(t)\to0$ for
$t\in\I(Y)$. We call $T^*(Y)=\sup\I(Y)$ the \emph{time of convergence}
and $r^*(Y)=Q_{T^*(Y)}$ the \emph{radius of convergence} of the expansion
of $Y$.
\item\label{it:char-radius}
With $\Lambda(Y)$ as in Definition~\ref{def:growth-rate} and the
convention $1/0=\infty$,
\[
 r^*(Y)\ge\min\{Q_T,\,1/\Lambda(Y)\}.
\]
\item\label{it:char-lower}
For $0\le k<n$ and $t\in[0,T]$,
\[
 \E|(\grad^kR_n(Y))_t|^2
 \ge\frac{Q_t^{\,n-k-1}}{2\,(n-k-1)!}
    \int_{\{s\le t:\ Q_s\le Q_t/(2n)\}}\E|\grad^nY_s|^2\,dQ_s .
\]
\end{enumerate}
\end{corollary}

\begin{proof}
\ref{it:char-criterion} is \eqref{eq:exact-remainder-norm}.
\ref{it:char-interval} $R_n(Y)$ is a square-integrable martingale, so
$t\mapsto\E|R_n(Y)_t|^2$ is nondecreasing; the bound on the supremum is
Doob's inequality.
\ref{it:char-radius} Let $t$ satisfy $Q_t\Lambda(Y)<1$ and choose $L>0$
with $\Lambda(Y)<L^2<1/Q_t$. With $C_L$ as in
Theorem~\ref{thm:cauchy-hadamard},
\[
 \varepsilon_n(t)\le\frac{Q_t^{\,n-1}}{(n-1)!}\norm{\grad^nY}_{\Lx}^2
 \le C_L\,n\,L^2\,(Q_tL^2)^{n-1}\longrightarrow0 ,
\]
so $t\in\I(Y)$.
\ref{it:char-lower} On the set where $Q_s\le Q_t/(2n)$, Bernoulli's
inequality gives
$(Q_t-Q_s)^{j}\ge Q_t^{\,j}(1-\tfrac{1}{2n})^{j}\ge\tfrac12Q_t^{\,j}$ for
$0\le j\le n-1$. Insert this with $j=n-k-1$ into
\eqref{eq:exact-remainder}.
\end{proof}

\begin{remark}\label{rem:exact-remainder}
\begin{enumerate}[label=\textup{(\alph*)},ref=\textup{(\alph*)}]
\item\label{it:exact-general}
Corollary~\ref{cor:characterization}\ref{it:char-interval} uses only that
$R_n(Y)$ is a square-integrable martingale. The interval $\I(Y)$ and the
time $T^*(Y)$ are therefore defined for every $X$ satisfying
\eqref{eq:bracket}. Without the Gaussian assumption, only
the inequality \eqref{eq:iterate-bound} is available: the conditions in
\ref{it:char-criterion}, with $B-Q_s$ in place of $Q_T-Q_s$ and the
expectation taken outside the integral, remain sufficient, while the
lower bound \ref{it:char-lower} is lost.
\item\label{it:exact-quadratic}
Corollary~\ref{cor:characterization}\ref{it:char-lower} shows that
divergence is decided by the size of $\grad^nY$ at quadratic-variation
times of order $Q_t/n$. Proposition~\ref{prop:sharpness} shows that the
bound in \ref{it:char-radius} is attained.
\item\label{it:exact-limit}
The series cannot converge to
a limit other than $Y$: if the partial sums
$S_n=\sum_{j<n}\J^j\Hh\grad^jY$ converge in $\Sn{1}$, then their limit is
$Y$. Thus convergence of the series \eqref{eq:series} in $\Sn{1}$ is
equivalent to $\varepsilon_n(T)\to0$. Indeed, $R_n(Y)=Y-S_n$ then
converges in $\Sn{1}$ to some $N\in\M$, and $R_n(Y)_T\to N_T$ in
$L^2(\Omega)$. Let $k\ge1$, let $g$ be a bounded deterministic Borel
function on $\{0<s_1<\cdots<s_k<T\}$, and put
\[
 I^X_k(g)=\int_{0<s_1<\cdots<s_k<T}
     g(s_1,\ldots,s_k)\,dX_{s_1}\cdots dX_{s_k}.
\]
For $n>k$, applying It\^o isometry $k$ times and Tonelli's theorem gives
\[
 \E\big[R_n(Y)_T\,I^X_k(g)\big]
 =\int_{0<s_1<\cdots<s_k<T}g(s_1,\ldots,s_k)\,
    \E\big[(\J^{n-k}\grad^nY)_{s_1}\big]\,dQ_{s_1}\cdots dQ_{s_k}=0 ,
\]
and $\E[R_n(Y)_T]=0$. Hence $N_T$ is orthogonal to the constants and to
every $I^X_k(g)$. Since $Q$ is continuous and strictly increasing, $X$ is
a Brownian motion run in the clock $Q$, and by the Wiener--It\^o chaos
decomposition \cite[Section~1.1]{Nualart2006} these random variables are
total in $L^2(\Omega,\mathcal F_T,\mathbb P)$. So $N_T=0$ and $N=0$.
\end{enumerate}
\end{remark}

\subsection{Sharpness:  conditional Laplace transform of a quadratic  functional}
\label{subsec:quadratic-threshold}

We call a process $Y$ \emph{smooth} if it belongs to $\Sn{\infty}$, and
\emph{analytic on $[0,t]$} if $t\in\I(Y)$, that is, if
$\E|R_n(Y)_t|^2\to0$, where $\I(Y)$ is the interval of
Corollary~\ref{cor:characterization}\ref{it:char-interval}. For $t=T$
this means that the expansion \eqref{eq:series} holds in $\Sn{1}$. The
bounded martingale \eqref{eq:quadratic-martingale} of
Example~\ref{ex:quadratic-functional} below shows the distinction between
these notions: the expansion \eqref{eq:series} may fail to converge for
bounded martingales with vertical derivatives of all orders.

\begin{proposition}[Smooth vs analytic martingales]
\label{prop:smooth-vs-analytic}
Let $W$ be a standard Brownian motion, $T>0$, $\lambda>0$, and
\begin{equation}
 M_t=\E\!\left[\exp\!\left(-\lambda\int_0^T W_s^2\,ds\right)
              \,\middle|\,\mathcal F_t^W\right].\label{eq:Laplace}
\end{equation}
Write $R_n=M-\sum_{j=0}^{n-1}\J^j\Hh\nabla_W^jM$ and set
\begin{equation}\label{eq:quadratic-threshold}
 \kappa=\sqrt{2\lambda},\qquad q_s=\kappa\tanh(\kappa(T-s)),
 \qquad \theta=Tq_0 .
\end{equation}
Then $0<M\le1$ and $M\in\mathcal S^{m,2}(W)$ for every integer $m\ge1$.
We distinguish three regimes:
\begin{enumerate}
\item If $\theta<1$, then $\norm{R_n}_m\to0$ for every fixed $m\ge1$.
\item If $\theta=1$, then $\norm{R_n}_1\to0$ and
$\E\sup_{t\le T}|R_n(t)|^2\to0$, whereas
$\norm{R_{2\ell}}_2\to\infty$ as $\ell\to\infty$.
\item If $\theta>1$, then $\E|R_{2\ell}(T)|^2\to\infty$ as $\ell\to\infty$.
\end{enumerate}
In particular, $M$ is analytic on $[0,T]$ precisely when
$\kappa T\tanh(\kappa T)\le1$.
\end{proposition}

\begin{proof}
Write $D_j=\nabla_W^j M$, $A_s=\exp(-\lambda\int_0^s W_u^2\,du)$,
$c_s=\cosh(\kappa(T-s))^{-1/2}$ and $g_q(x)=e^{-qx^2/2}$.
By \eqref{eq:quadratic-martingale}, which is verified in
Example~\ref{ex:quadratic-functional}, and It\^o's formula,
$D_j(s)=c_s A_s g_{q_s}^{(j)}(W_s)$: the coefficient of $dW_s$
in each such process is the next derivative. At each fixed order,
the drift and diffusion are bounded by polynomials in $|W_s|$,
uniformly in $s\le T$. This proves $M\in\mathcal S^{m,2}(W)$.

For $0\le k<n$, Theorem~\ref{thm:exact-remainder} with $X=W$ and $t=T$
gives
\begin{equation}\label{eq:quadratic-remainder-isometry}
 \E|(\nabla_W^kR_n)_T|^2
 =\frac{1}{(n-k-1)!}\int_0^T(T-s)^{n-k-1}\E|D_n(s)|^2\,ds .
\end{equation}
Let $Z$ be an independent standard normal variable and put
$\mu_n=\E|Z|^n$. From $g_q(x)=\E e^{i\sqrt q\,xZ}$ we obtain
$|D_n(s)|\le q_0^{n/2}\mu_n$. Hence
\begin{equation}\label{eq:quadratic-order-bound}
 \E|(\nabla_W^kR_n)_T|^2\le U_{n,k},
 \qquad U_{n,k}:=\frac{T^{n-k}q_0^n\mu_n^2}{(n-k)!}.
\end{equation}

For even $n$, differentiating the same Fourier representation and
using $\cos y\ge1-y^2/2$ gives
\[
 (-1)^{n/2}\E D_n(s)\ \ge\
 c_s q_s^{n/2}\mu_n
 \left(1-\frac{\lambda s^2}{2}-\frac{(n+1)q_s s}{2}\right).
\]
Here $\E A_s\ge1-\lambda s^2/2$, $\E[A_sW_s^2]\le s$ and
$\mu_{n+2}=(n+1)\mu_n$. Choose a sufficiently small $\eta>0$.
On $0\le s\le\eta/n$ the parenthesis is at least $1/2$ for all
large $n$. Since $c_s\ge c_0>0$ and $q_s\ge q_0-2\lambda s$,
Jensen's inequality gives $\E|D_n(s)|^2\ge c\,q_0^n\mu_n^2$
there, with $c>0$ independent of even $n$.
Corollary~\ref{cor:characterization}\ref{it:char-lower}, with $Q_t=t$
and $t=T$, then gives for fixed $k$ and all large even $n$
\[
 \E|(\nabla_W^kR_n)_T|^2
 \ge\frac{T^{n-k-1}}{2\,(n-k-1)!}
    \int_0^{\min\{T/2,\eta\}/n}\E|D_n(s)|^2\,ds
 \ge c_kU_{n,k},
 \qquad c_k=\frac{c\min\{T/2,\eta\}}{4T}.
\]

Stirling's formula gives $\mu_n^2/n!\asymp n^{-1/2}$, so that
$U_{n,k}\asymp_{k,T}n^{k-1/2}\theta^n$ for fixed $k$.
If $\theta<1$, the bound $|D_n(s)|\le q_0^{n/2}\mu_n$ gives
$\norm{D_n}_{\mathcal L^2(W)}^2\le Tq_0^n\mu_n^2$, hence
$\Lambda(M)\le q_0$ in the notation of Definition~\ref{def:growth-rate}.
Here $B=T$, so $B\,\Lambda(M)\le\theta<1$ and
Theorem~\ref{thm:cauchy-hadamard} gives the first regime.
For the other two regimes, recall from \eqref{eq:exact-remainder-norm}
that, for $n\ge m$, $\norm{R_n}_m^2$ is the sum over $0\le k<m$ of the
terminal second moments in \eqref{eq:quadratic-remainder-isometry}.
If $\theta=1$, then $\norm{R_n}_1^2\le U_{n,0}\asymp n^{-1/2}\to0$, Doob's
inequality yields
$\E\sup_{t\le T}|R_n(t)|^2\le4\E|R_n(T)|^2\to0$, and
$\norm{R_{2\ell}}_2^2\ge c_1U_{2\ell,1}\asymp\ell^{1/2}\to\infty$.
If $\theta>1$, then $\E|R_{2\ell}(T)|^2\ge c_0U_{2\ell,0}\to\infty$.
\end{proof}

\begin{proposition}[Sharpness of the convergence criteria]
\label{prop:sharpness}
Let $X=W$ on $[0,T]$, so that $B=T$ and $Q_t=t$, and let $M$, $q_0$ and
$\theta=Tq_0$ be as in Proposition~\ref{prop:smooth-vs-analytic}. Then, in
the notation of Definition~\ref{def:growth-rate} and
Corollary~\ref{cor:characterization},
\[
 \Lambda(M)=q_0,\qquad B\,\Lambda(M)=\theta,\qquad
 \I(M)=\{t\in[0,T]:tq_0\le1\},\qquad r^*(M)=\min\{T,1/q_0\}.
\]
Consequently:
\begin{enumerate}[label=\textup{(\roman*)},ref=\textup{(\roman*)}]
\item\label{it:sharp-ch}
The first regime of Proposition~\ref{prop:smooth-vs-analytic} is the case
$\|[X]\|_{\infty}\,\Lambda(M)<1$ of Theorem~\ref{thm:cauchy-hadamard}. The second regime
shows that the conclusion of Theorem~\ref{thm:cauchy-hadamard} for $m=2$
fails when $\|[X]\|_{\infty}\,\Lambda(M)=1$. The third regime shows that it fails for
$m=1$ when $\|[X]\|_{\infty}\,\Lambda(M)>1$.
\item\label{it:sharp-radius}
The lower bound $r^*(Y)\ge\min\{Q_T,1/\Lambda(Y)\}$ of
Corollary~\ref{cor:characterization}\ref{it:char-radius} is attained for
$Y=M$.
\end{enumerate}
\end{proposition}

\begin{proof}
Write $D_n=\nabla_W^nM$ and $\mu_n=\E|Z|^n$ for a standard normal $Z$, as
in the proof of Proposition~\ref{prop:smooth-vs-analytic}. That proof
shows that $|D_n(s)|\le q_0^{n/2}\mu_n$ for all $n$ and $s\le T$, and
that there are $\eta>0$ and $c>0$ with
$\E|D_n(s)|^2\ge c\,q_0^n\mu_n^2$ for $0\le s\le\eta/n$ and all large
even $n$. Hence
\[
 \frac{c\,\eta}{n}\,q_0^n\mu_n^2
 \le\norm{D_n}_{\mathcal L^2(W)}^2
 =\int_0^T\E|D_n(s)|^2\,ds\le T\,q_0^n\mu_n^2 ,
\]
the lower bound holding for all large even $n$. Stirling's formula gives
$\mu_n^2/n!\asymp n^{-1/2}$. Dividing by $n!$ and taking $n$-th roots
yields $\Lambda(M)=q_0$.

Let $0<t\le T$. By \eqref{eq:exact-remainder} with $k=0$ and the upper
bound on $D_n$,
\[
 \E|R_n(t)|^2\le\frac{t^nq_0^n\mu_n^2}{n!}\asymp n^{-1/2}(tq_0)^n ,
\]
which tends to zero when $tq_0\le1$. By
Corollary~\ref{cor:characterization}\ref{it:char-lower} with $k=0$ and
the lower bound on $D_n$, for all large even $n$,
\[
 \E|R_n(t)|^2
 \ge\frac{t^{n-1}}{2\,(n-1)!}\int_0^{\min\{t/2,\eta\}/n}\E|D_n(s)|^2\,ds
 \ge\frac{c\min\{t/2,\eta\}}{2t}\,\frac{t^nq_0^n\mu_n^2}{n!},
\]
which tends to infinity when $tq_0>1$. Hence
$\I(M)=\{t\in[0,T]:tq_0\le1\}$ and $r^*(M)=\min\{T,1/q_0\}$. Since
$Q_T=T$ and $\Lambda(M)=q_0$, this is \ref{it:sharp-radius}, and
\ref{it:sharp-ch} follows from $B\,\Lambda(M)=\theta$.
\end{proof}

\begin{remark}
The martingale in Proposition \ref{prop:smooth-vs-analytic} is the conditional version of a classical Cameron–Martin formula \cite{DonatiMartinYor1993}. Writing $A_T=\int_0^T W_s^2\,ds$ and $\kappa=\sqrt{2\lambda}$, $M_0$ is the Laplace transform
\[
M_0=\mathbb E[e^{-\lambda A_T}]
    =\frac{1}{\sqrt{\cosh(\kappa T)}}.
\]
The process \(M_t=\mathbb E[e^{-\lambda A_T}\mid\mathcal F_t]\) is the corresponding Feynman–Kac martingale for the harmonic oscillator potential \(V(x)=\lambda x^2\). Jeanblanc, Pitman and Yor \cite{jeanblanc1997} give the transform for Brownian motion started at an arbitrary \(x\), which yields \eqref{eq:quadratic-martingale} by conditioning. Friz, Gatheral and Radoičić use this same functional in their cumulant expansion \cite{FrizGatheralRadoicic2022}. 

Proposition~\ref{prop:smooth-vs-analytic} identifies a genuine difference
between the expansion \eqref{eq:series} and the Wiener chaos expansion:
the chaos expansion of $F=\exp(-\lambda\int_0^TW_s^2\,ds)$ converges in
$L^2(\Omega)$ for every $\lambda,T>0$, whereas the expansion
\eqref{eq:series} of $M$ diverges when $\kappa T\tanh(\kappa T)>1$.
\end{remark}

\section{Examples and interpretation}\label{sec:examples}

The standing assumptions remain in force. The additional conditions on $a$
in the examples ensure square integrability of the displayed drift densities.

\begin{remark}[Quadratic variation and Sobolev regularity]
\label{rem:quadratic-variation-sobolev}
Let $X_t=\int_0^t (T-s)^{-3/8}\,dW_s$. Its quadratic variation density
is $a_t=(T-t)^{-3/4}$ for $t<T$, so $[X]_T=4T^{1/4}$.
By It\^o's formula, $X^2$ has drift density $a$, and
$\int_0^T a_t^2\,dt=\infty$. Thus $X^2\notin\Sn{1}$.
\end{remark}

\subsection{Basic examples and  relation with Wiener chaos expansion}

\begin{example}[The stochastic exponential]\label{ex:stochastic-exponential}
For $\lambda\in\R$, let
\[
 Y_t=\exp\!\left(\lambda X_t-\tfrac12\lambda^2[X]_t\right).
\]
Since $[X]_T\le B$, this is a square-integrable martingale and
$dY=\lambda Y\,dX$. Thus $\grad^jY=\lambda^jY$ and
$\Hh\grad^jY=\lambda^j$. Since
$\norm{\grad^jY}_{\Lx}=|\lambda|^j\norm{Y}_{\Lx}$,
Theorem~\ref{thm:cauchy-hadamard} gives
\[
 Y=\sum_{j=0}^{\infty}\lambda^j\J^j1
\]
in every fixed Sobolev order.   Moreover
$\norm{Y}_{*,\infty,\alpha}^2=\sum_{j\ge0}(\alpha\lambda^2)^j$, so by
Theorem~\ref{thm:geometry-infinite} the process $Y$ belongs to
$\mathcal S^{\infty,2}_\alpha(X)$ if and only if $\alpha\lambda^2<1$, and
the series then converges in $\mathcal S^{\infty,2}_\alpha(X)$.
\end{example}

\begin{example}[Discontinuous dependence on a past barrier]\label{ex:barrier}
Take $X=W$. Fix $0<\tau<T$ and $b>0$, and put
\[
 \xi=\mathbf1_{\{\sup_{s\le\tau}W_s>b\}},\qquad
 h=T-\tau,\qquad \rho(t)=\left(\frac{(t-\tau)_+}{h}\right)^2,
 \qquad U_t=W_t-W_\tau\quad(t\ge\tau).
\]
The bounded random variable $\xi$ is $\mathcal F_\tau$-measurable.
All processes below are zero on $[0,\tau]$; the factor $\rho$ makes
their successive weak derivatives continuous at $\tau$.

\emph{(a) A cosine functional.}
For $t>\tau$, set $Y_t=\xi\rho(t)\cos U_t$ and
$q(t)=\rho'(t)-\rho(t)/2$. It\^o's formula gives, for every $j\ge0$,
\[
 \grad^jY_t=\xi\rho(t)\cos(U_t+j\pi/2),\qquad
 \drift(\grad^jY)_t=\xi q(t)\cos(U_t+j\pi/2).
\]
The drifts are square integrable in time and the diffusion coefficients
belong to $\Lx$ at every order. Hence $Y\in\Sn{\infty}$, with
\[
 f_j(Y)_t=\xi\int_\tau^t q(s)\cos(U_s+j\pi/2)\,ds,\qquad
 \norm{\grad^jY}_{\Lx}^2\le\int_\tau^T\rho(s)^2\,ds=\frac h5.
\]
Thus $\Lambda(Y)=0$, and Theorem~\ref{thm:cauchy-hadamard} gives
convergence in every fixed Sobolev order. More precisely,
\eqref{eq:iterate-bound} with $B=T$ yields
\[
 \E\left|Y_T-\sum_{j=0}^{n-1}(\J^jf_j(Y))_T\right|^2
 \le\frac{1}{(n-1)!}\int_\tau^T(T-s)^{n-1}\rho(s)^2\,ds
 =\frac{24h^n}{(n+4)!}.
\]

\emph{(b) A quadratic functional.}
For $t>\tau$, set $Z_t=\xi\rho(t)U_t^2$. Then
\[
 \grad Z=2\xi\rho U,\qquad \grad^2Z=2\xi\rho,\qquad \grad^3Z=0.
\]
It\^o's formula and Gaussian moments show that $Z\in\Sn{\infty}$.
Writing $g_j=\Hh\grad^jZ$, its coefficients are
\[
 \begin{aligned}
g_0(t)=\xi\int_\tau^t\big(\rho'(s)U_s^2+\rho(s)\big)\,ds,\qquad g_1(t)=2\xi\int_\tau^t\rho'(s)U_s\,ds,\qquad
 g_2(t)=2\xi\rho(t).
 \end{aligned}
\]
Theorem~\ref{thm:finite} gives the exact expansion
$Z=g_0+\J g_1+\J^2g_2$.
For both examples, \eqref{eq:quadrature} below evaluates the terms
by time integration.

Neither terminal value belongs to the Malliavin space $\mathbb D^{1,2}$.
Indeed, independence of the increments after $\tau$ gives
$\E[Y_T\mid\mathcal F_\tau]=e^{-h/2}\xi$ and
$\E[Z_T\mid\mathcal F_\tau]=h\xi$.
Conditional expectation onto $\mathcal F_\tau$ preserves $\mathbb D^{1,2}$,
whereas a nonconstant indicator cannot belong to that space
\cite[Chapter~1]{Nualart2006}. Since $0<\mathbb P(\xi=1)<1$, either
terminal value being Malliavin differentiable would give a contradiction.

The displayed path functionals are discontinuous at histories whose
maximum up to $\tau$ equals $b$, when the factor involving $U_t$ is nonzero.
By full support of Wiener measure, this discontinuity cannot be removed
by choosing a continuous version. Thus neither functional has a globally
   $\mathbb{C}^{1,2}$ functional representation \cite[Definition~3.6]{CF}.
Their endpoint vertical derivatives nevertheless exist: for $t>\tau$
the endpoint perturbation leaves the barrier event unchanged.
The weak formulation accommodates the discontinuous dependence on the past.
\end{example}

\begin{example}[Sobolev level versus Wiener chaos]\label{ex:sobolev-chaos}
Take $X=W$ and set
\[
 f_t=\int_0^tW_s\,ds,\qquad Y=\J f.
\]
Here $f\in\A$, $\grad Y=f$ and $\grad^2Y=0$, so $Y\in\mathcal J_1$.
The stochastic Fubini theorem gives
\[
 Y_T=\int_0^T\int_0^u(u-s)\,dW_s\,dW_u,
\]
which is a nonzero element of the second Wiener chaos. Indeed,
\[
 \E\big[Y_T(\J^21)_T\big]
 =\int_0^T\E[f_tW_t]\,dt=\frac{T^3}{6}>0.
\]
Here $Y$ belongs to $\mathcal J_1$, while $\J^21$ belongs to
$\mathcal J_2$. The random coefficient $f$ accounts for the second
Wiener chaos in $Y_T$.
\end{example}

\subsection{Evaluating terms by  time integration}

For explicit evaluation of further examples, define the polynomials
\begin{equation}\label{eq:ito-polynomials}
 \mathcal P_j(x,q)
 =\sum_{k=0}^{\lfloor j/2\rfloor}
   \frac{(-1)^k x^{j-2k}q^k}{2^k k!(j-2k)!}.
\end{equation}
In particular, $\mathcal P_0=1$, $\mathcal P_1=x$,
$\mathcal P_2=(x^2-q)/2$, $\mathcal P_3=(x^3-3xq)/6$, and
$\mathcal P_4=(x^4-6x^2q+3q^2)/24$.
If $f_t=c+\int_0^t h_s\,ds\in\A$, then, for $j\ge0$,
\begin{equation}\label{eq:quadrature}
 (\J^jf)_t
 =c\,\mathcal P_j(X_t,Q_t)
  +\int_0^t\mathcal P_j(X_t-X_s,Q_t-Q_s)h_s\,ds.
\end{equation}
Indeed, for $j\ge1$, $\partial_x\mathcal P_j=\mathcal P_{j-1}$ and
$\partial_q\mathcal P_j+\tfrac12\partial_{xx}\mathcal P_j=0$.
It\^o's formula therefore identifies
$\mathcal P_j(X_t-X_s,Q_t-Q_s)$ with the $j$-fold iterated integral
of $1$ over $(s,t)$; stochastic Fubini gives \eqref{eq:quadrature}.
Bounded total quadratic variation and $\E\int_0^T|h_s|^2ds<\infty$
justify the interchanges. The integral on the right is a time integral,
even though its kernel contains $X_t$. Thus an explicitly known drift
density of a coefficient gives a direct way to evaluate its expansion
term without nested stochastic integration.

\begin{example}[A fourth-power deviation from a running average]
\label{ex:moving-average}
Assume additionally $a_t\le K$ for a deterministic $K<\infty$.
Fix $\gamma>0$ and define
\[
 B_t=\gamma\int_0^t e^{-\gamma(t-s)}X_s\,ds,
 \qquad Z_t=X_t-B_t,\qquad Y_t=Z_t^4.
\]
Here $dB_t=\gamma Z_t\,dt$ and
$dZ_t=dX_t-\gamma Z_t\,dt$. Consequently,
\[
 \grad^jY_t=\frac{4!}{(4-j)!}Z_t^{4-j}\quad(0\le j\le4),
 \qquad \grad^jY=0\quad(j\ge5).
\]
The coefficients $f_j=f_j(Y)$ are $f_4=24$ and
$f_j(t)=\int_0^t b_j(s)\,ds$ for $0\le j\le3$, where
\begin{equation}\label{eq:average-coefficients}
 \begin{aligned}
 b_0&=-4\gamma Z^4+6aZ^2,&
 b_1&=-12\gamma Z^3+12aZ,\\
 b_2&=-24\gamma Z^2+12a,&
 b_3&=-24\gamma Z.
 \end{aligned}
\end{equation}
These follow by applying It\^o's formula to the displayed derivatives.
Bounded total quadratic variation gives moments of all orders for
$\sup_{t\le T}|X_t|$, and $\sup_{t\le T}|B_t|\le\sup_{t\le T}|X_t|$.
Together with $a\le K$, this makes the coefficient drifts square integrable and
$Y\in\Sn{\infty}$.
The expansion terminates exactly:
\begin{equation}\label{eq:average-expansion}
 Y=f_0+\J f_1+\J^2f_2+\J^3f_3+24\J^41.
\end{equation}
In particular, \eqref{eq:quadrature} gives the entirely explicit identity
\begin{equation}\label{eq:average-quadrature}
 Z_t^4=24\mathcal P_4(X_t,Q_t)
 +\int_0^t\sum_{j=0}^3
       \mathcal P_j(X_t-X_s,Q_t-Q_s)b_j(s)\,ds.
\end{equation}
This example includes dependence on the past through $B$ and
applies to drivers satisfying the standing hypotheses and the additional
density bound. A concrete non-Gaussian driver is the strong solution of
$dX_t=(2+\tanh X_t)\,dW_t$, $X_0=0$.
Its coefficient is Lipschitz and lies between $1$ and $3$, so $a\le9$;
moreover $W=\int(2+\tanh X)^{-1}\,dX$, so the natural filtrations agree
and predictable representation holds. No derivative of $a$ is required.
\end{example}

\begin{example}[Conditional Laplace transform of $\int_0^TW_s^2\,ds$]
\label{ex:quadratic-functional} 
Take $X=W$ and, for $\lambda>0$, consider the terminal functional and its
conditional expectation
\[
 F=\exp\!\left(-\lambda\int_0^T W_s^2\,ds\right),
 \qquad M_t=\E[F\mid\mathcal F_t].
\]
Set $\kappa=\sqrt{2\lambda}$,
$q_t=\kappa\tanh(\kappa(T-t))$, and
$c_t=\cosh(\kappa(T-t))^{-1/2}$. Then
\begin{equation}\label{eq:quadratic-martingale}
 M_t=c_t\exp\!\left(-\lambda\int_0^t W_s^2\,ds
                         -\tfrac12q_tW_t^2\right).
\end{equation}
To check this formula directly, use $q'=q^2-2\lambda$ and
$c'/c=q/2$ in It\^o's formula. The right-hand side has differential
$dM_t=-q_tW_tM_t\,dW_t$, takes values in $(0,1]$, and equals $F$ at $T$.
It is therefore the stated conditional expectation.

Successive vertical derivatives are
\begin{equation}\label{eq:quadratic-derivatives}
 \begin{aligned}
 \grad M=-qWM,\qquad
 \grad^2M=(q^2W^2-q)M,\qquad
 \grad^3M=(3q^2W-q^3W^3)M.
 \end{aligned}
\end{equation}
Every higher derivative is likewise a polynomial in $W_t$, with bounded
deterministic coefficients, multiplied by $M_t$.
Their drift and diffusion coefficients have finite second moments, so
$M\in\Sn{\infty}$. Direct differentiation gives
$\drift(\grad M)=2\lambda WM$ and
$\drift(\grad^2M)=2\lambda(1-2qW^2)M$.
Writing $m_0=c_0$, the first three coefficients are thus
\[
 f_0(M)_t=m_0,\qquad
 f_1(M)_t=2\lambda\int_0^t W_sM_s\,ds,\qquad
 f_2(M)_t=-q_0m_0+
       2\lambda\int_0^t(1-2q_sW_s^2)M_s\,ds.
\]
For the three-term truncation
$S_3=f_0(M)+\J f_1(M)+\J^2f_2(M)$,
formula \eqref{eq:quadrature} yields
\begin{equation}\label{eq:quadratic-truncation}
 \begin{aligned}
 S_3(t)={}&m_0\left[1-\frac{q_0}{2}(W_t^2-t)\right]
       +2\lambda\int_0^t(W_t-W_s)W_sM_s\,ds\\
 &+\lambda\int_0^t
       \big[(W_t-W_s)^2-(t-s)\big](1-2q_sW_s^2)M_s\,ds.
 \end{aligned}
\end{equation}
Thus this approximation to the conditional expectation is computable
from the observed Brownian path using  time integrals.
Its exact remainder is
\[
 M-S_3=\J^3\big[(3q^2W-q^3W^3)M\big].
\]
Moreover, \eqref{eq:iterate-bound} with $B=T$, $M\le1$, and Gaussian moments give
\begin{equation}\label{eq:quadratic-error}
 \begin{aligned}
 \E|F-S_3(T)|^2
 &\le\frac12\int_0^T(T-s)^2
       \big(9q_s^4s-18q_s^5s^2+15q_s^6s^3\big)\,ds\\
 &\le\frac{3q_0^4T^4+q_0^6T^6}{8}.
 \end{aligned}
\end{equation}
For the last inequality, discard the negative term and use
$0\le q_s\le q_0$. Proposition~\ref{prop:smooth-vs-analytic} determines precisely when the full expansion converges for this martingale.

\end{example}

\subsection{Euler schemes and vertical regularity}\label{sec:euler}

Consider the scalar SDE $dZ_t=b(t,Z_t)\,dt+\sigma(t,Z_t)\,dX_t$,
with deterministic initial value and globally Lipschitz coefficients of
linear growth. On a deterministic grid $0=t_0<\cdots<t_N=T$, its Euler
scheme is
\begin{equation}\label{eq:euler-scheme}
 Z^\pi_0=z_0,\qquad
 Z^\pi_{k+1}=Z^\pi_k+b(t_k,Z^\pi_k)\Delta t_k
                  +\sigma(t_k,Z^\pi_k)\Delta X_k,
\end{equation}
where $\Delta t_k=t_{k+1}-t_k$ and $\Delta X_k=X_{t_{k+1}}-X_{t_k}$.
Thus $G^\pi=g(Z^\pi_N)$ is a cylindrical functional of $X$.

In the Brownian case  
the weak Euler functional representing $M^\pi_t=\E[G^\pi\mid\mathcal F_t]$
is infinitely vertically differentiable for $t<T$ \cite[Theorem~3.1]{CL2016}, even for continuous
payoffs of polynomial growth and without differentiability of the SDE
coefficients. The smoothing comes from integration against the Gaussian
density of the remaining increment in each grid interval. 

\begin{remark}[A jump in the weak derivative of an Euler martingale]
\label{rem:euler-grid-regularity}
The terminal value of the two-step Euler scheme for $dZ=Z\,dW$, $Z_0=1$,
on $\{0,\tau,T\}$ is
$G^\pi=(1+W_\tau)(1+W_T-W_\tau)$, a polynomial cylinder. Its martingale
integrand is
\[
 \nabla_W M^\pi_t=
 \begin{cases}
  1,&t<\tau,\\
  1+W_\tau,&t>\tau.
 \end{cases}
\]
The jump at $\tau$ has size $W_\tau$, which is nonzero almost surely.
Thus the integrand has no continuous representative and
$M^\pi\notin\mathcal S^{2,2}(W)$, even though its representing weak
Euler functional is vertically smooth for $t<T$.
\end{remark}

\begin{example}[A smooth realization of an Euler terminal value]
\label{ex:euler-terminal}
The same terminal value may be realized by a different adapted process
to which our theorems apply. Put $\tau=t_{N-1}$, $h=T-\tau$, and
\[
 c=Z^\pi_{N-1}+b(\tau,Z^\pi_{N-1})h,\qquad
 \beta=\sigma(\tau,Z^\pi_{N-1}),\qquad
 V_t=c+\beta(X_t-X_\tau)\quad(t\ge\tau).
\]
Here $c$ and $\beta$ are $\mathcal F_\tau$-measurable, and
$V_T=Z^\pi_N$. Let
$\rho(t)=((t-\tau)_+/h)^2$ and define
\[
 Y_t=0\quad(t\le\tau),\qquad
 Y_t=\rho(t)g(V_t)\quad(t>\tau).
\]
Then $Y_T=G^\pi$.  $\rho$ is $C^1$ and   the derivatives are
continuous at $\tau$ and equal to zero. For a smooth $g$ whose derivatives
have polynomial growth, It\^o's formula gives, for $t>\tau$,
\begin{equation}\label{eq:euler-derivatives}
 \begin{aligned}
  \grad^jY_t=\rho(t)\beta^j g^{(j)}(V_t),\qquad
  \drift(\grad^jY)_t
    =\rho'(t)\beta^j g^{(j)}(V_t)
      +\tfrac12\rho(t)a_t\beta^{j+2}g^{(j+2)}(V_t).
 \end{aligned}
\end{equation}
Both processes are zero before $\tau$. Bounded total quadratic variation
and the finite Euler recursion give moments of all orders for $c$,
$\beta$ and $\sup_{t\ge\tau}|V_t|$, so the diffusion coefficients belong
to $\Lx$ at every order. If additionally $a_t\le K$ on $(\tau,T]$ for
a deterministic $K<\infty$, the drift densities are square integrable
in time at every order, and $Y\in\Sn{\infty}$.
Its coefficients are obtained by integrating the second formula in
\eqref{eq:euler-derivatives} from $\tau$.

For the Euler terminal value itself, take $g(v)=v$. Here the term involving
$a$ vanishes, so $Y\in\Sn{\infty}$ without a density bound.
Then $\grad^2Y=0$, and Theorem~\ref{thm:finite} gives the exact identity
\begin{equation}\label{eq:euler-value}
 Z^\pi_N=\int_\tau^T\rho'(s)V_s\,ds
                  +\int_\tau^T\rho(s)\beta\,dX_s.
\end{equation}
This is the first-order instance of the construction.

For a non-polynomial example, take $g(v)=\cos v$ and assume
$|\sigma|\le L$. For this payoff, the weaker condition
$\E\int_\tau^T a_s^2\,ds<\infty$ suffices for membership in
$\Sn{\infty}$. Set $q_s=\rho'(s)-\tfrac12\rho(s)a_s\beta^2$.
The first three coefficients, zero for $t\le\tau$, are
\begin{equation}\label{eq:euler-coefficients}
 \begin{aligned}
 f_0(Y)_t=\int_\tau^t q_s\cos V_s\,ds,\quad
 f_1(Y)_t=-\beta\int_\tau^t q_s\sin V_s\,ds,\quad
 f_2(Y)=-\beta^2 f_0(Y).
 \end{aligned}
\end{equation}
More generally, replace the integrand in $f_0$ by
$\beta^j q_s\cos(V_s+j\pi/2)$ to obtain $f_j$.
Formula~\eqref{eq:quadrature} evaluates their expansion terms by
time integrals. Since $|\grad^nY_t|\le\rho(t)L^n$,
Lemma~\ref{lem:iterates} gives the explicit terminal error bound
\begin{equation}\label{eq:euler-error}
 \begin{aligned}
 \E\left|\cos Z^\pi_N-\sum_{j=0}^{n-1}(\J^j f_j(Y))_T\right|^2
 &\le \frac{L^{2n}}{(n-1)!}
    \E\int_\tau^T(B-Q_s)^{n-1}\rho(s)^2\,dQ_s\\
 &\le \frac{(BL^2)^n}{n!}.
 \end{aligned}
\end{equation}
Here $n\ge 1$. For the last inequality, we use $0\le\rho\le1$, $Q_T\le B$, and
$\int_0^T(B-Q_s)^{n-1}\,dQ_s\le B^n/n$.
The same bound gives $\Lambda(Y)=0$, so the series also converges in
every $\Sn{n}$ by Theorem~\ref{thm:cauchy-hadamard}.
\end{example}

\section{Applications}\label{sec:expansion-applications}
We outline in this section a few applications which illustrate the usefulness of the functional expansions studied in this paper.


\subsection{Local expansions on stopping intervals chosen by quadratic variation}
\label{subsec:local-quadratic-variation}

For this subsection we allow $X$ to be a continuous local martingale
with $Q=[X]$ and $Q_T<\infty$ almost surely. Let $\tau\le\sigma\le T$
be stopping times such that $Q_\sigma-Q_\tau\le\delta$ almost surely,
where $\delta>0$ is deterministic. The required regularity of $Y$
can be specified entirely on this interval. Write $Z_0=Y$ and suppose
that there are continuous adapted $Z_0,\ldots,Z_{n-1}$, predictable
$b_0,\ldots,b_{n-1}$ and predictable $Z_n$ satisfying
\begin{equation}\label{eq:stopped-hierarchy}
 Z_j(t)=Z_j(\tau)+\int_\tau^t b_j(s)\,ds+\int_\tau^t Z_{j+1}(s)\,dX_s,
 \qquad \tau\le t\le\sigma,\quad 0\le j<n .
\end{equation}
Assume $Z_j(\tau)\in L^2$ and $\E\int_\tau^\sigma |b_j(s)|^2ds<\infty$
for $j<n$, and $\E\int_\tau^\sigma|Z_n|^2dQ<\infty$. Under the
standing Sobolev hypotheses these processes are $Z_j=\grad^jY$.
On $[\tau,\sigma]$ put
\[
 (\J_\tau u)_t=\int_\tau^t u_s\,dX_s,\qquad
 f_j^\tau(t)=Z_j(\tau)+\int_\tau^t b_j(s)\,ds,\qquad \J_\tau^0=I.
\]
In particular, the initial value of each restarted coefficient
is its derivative value at $\tau$.

\begin{proposition}[Expansion on a stopping interval]
\label{prop:stopped-expansion}
Under \eqref{eq:stopped-hierarchy}, the following identity holds
throughout $[\tau,\sigma]$ almost surely:
\begin{equation}\label{eq:stopped-expansion}
 Y_t=\sum_{j=0}^{n-1}(\J_\tau^j f_j^\tau)_t+R_n^\tau(t),
 \qquad R_n^\tau=\J_\tau^n Z_n.
\end{equation}
With $\E_\tau=\E[\,\cdot\mid\mathcal F_\tau]$,
\begin{equation}\label{eq:stopped-weighted-bound}
 \E_\tau\!\left[\sup_{\tau\le t\le\sigma}|R_n^\tau(t)|^2\right]
 \le \frac{4}{(n-1)!}\,
 \E_\tau\int_\tau^\sigma
       (\delta-Q_s+Q_\tau)^{n-1}|Z_n(s)|^2\,dQ_s .
\end{equation}
If $|Z_n|\le K_n$ on the interval, for deterministic $K_n$,
the right-hand side is at most $4K_n^2\delta^n/n!$.
\end{proposition}

\begin{proof}
The stopped increment $X^\sigma-X^\tau$ has total quadratic
variation $Q_\sigma-Q_\tau\le\delta$. The weighted It\^o estimate
in the proof of Lemma~\ref{lem:iterates} applies to this martingale.
In particular, all iterates of $Z_n$ are square integrable on the
interval. The $f_j^\tau$ are also square integrable against $dQ$
by the bound on $Q_\sigma-Q_\tau$ and Cauchy--Schwarz in time.
Successive substitution in \eqref{eq:stopped-hierarchy} now yields
\eqref{eq:stopped-expansion}. For $D\in\mathcal F_\tau$, apply
the weighted estimate to
$\mathbf1_D\mathbf1_{(\tau,\sigma]}Z_n$ and use Doob's $L^2$
inequality for the resulting martingale. Since the indicator of
$D$ factors out of every integral after $\tau$, this proves
\eqref{eq:stopped-weighted-bound}. If $|Z_n|\le K_n$, integration against
$dQ_s$ gives
$\int_\tau^\sigma(\delta-Q_s+Q_\tau)^{n-1}\,dQ_s\le\delta^n/n$.
\end{proof}

Starting at $\tau_0=0$, define
\begin{equation}\label{eq:quadratic-variation-grid}
 \tau_{r+1}=\inf\{t\ge\tau_r:Q_t-Q_{\tau_r}\ge\delta\}\wedge T,
 \qquad \inf\varnothing=\infty ,
\end{equation}
where the infimum is taken over $t\in[\tau_r,T]$. Continuity of $Q$
and $Q_T<\infty$ imply that this partition reaches $T$ after
finitely many intervals almost surely. Suppose the local hypotheses
hold to every order on these intervals, with $|Z_n|\le CL^n\sqrt{n!}$
for deterministic $C,L>0$. For $\delta L^2<1$,
\eqref{eq:stopped-weighted-bound} bounds the conditional expected
squared supremum of the error on each interval by $4C^2(\delta L^2)^n$.
This is the counterpart of Theorem~\ref{thm:cauchy-hadamard} on stopping
intervals: by Remark~\ref{rem:cauchy-hadamard}\ref{it:ch-pointwise} the
pointwise bound corresponds to a growth rate at most $L^2$, and $\delta$
plays the role of $B$.
For the martingale of Proposition~\ref{prop:smooth-vs-analytic},
$|D_n|\le q_0^{n/2}\mu_n$ and $\sup_n\mu_n^2/n!<\infty$.
Thus restarting on intervals of length $\delta<1/q_0$ gives
local convergence even when \eqref{eq:quadratic-threshold} gives
$\theta>1$ for the full interval, in agreement with the radius of
convergence $r^*(M)=\min\{T,1/q_0\}$ of Proposition~\ref{prop:sharpness}.

\subsection{Approximation of martingale representations}
\label{subsec:approx-martingale-representations}
Assume as before that $[X]_T\leq B$.
Let $F\in L^2(\mathcal F_T)$,  and assume
$M_t=\E[F\mid\mathcal F_t]$ belongs to $\Sn{n}$ so $\phi=\grad M$ in $\Lx$.
With $f_j(M)=\Hh\grad^jM$ define
\begin{equation}\label{eq:integrand-truncation}
 \widehat\phi_n=\sum_{j=1}^{n-1}\J^{j-1} f_j(M),
 \qquad n\ge1 ,
\end{equation}
where the empty sum is zero. Since $f_0(M)=M_0$, applying $\grad$
to \eqref{eq:finite} gives
$\phi-\widehat\phi_n=\J^{n-1}\grad^nM$ in $\Lx$.
Consequently $R_n=\J(\phi-\widehat\phi_n)$, so It\^o isometry
and \eqref{eq:iterate-bound} give
\begin{equation}\label{eq:integrand-error}
 \E\int_0^T|\phi_s-\widehat\phi_n(s)|^2\,dQ_s
 =\E|R_n(T)|^2
 \le\frac1{(n-1)!}\E\int_0^T(B-Q_s)^{n-1}|\grad^nM_s|^2\,dQ_s .
\end{equation}
In particular, the derivative-growth condition of
Corollary~\ref{cor:convergence} gives convergence of
\eqref{eq:integrand-truncation} in $\Lx$.
For the martingale \eqref{eq:quadratic-martingale}
the exact integrand is $\phi_t=-q_t W_t M_t$. Using the drifts of
the first two derivatives in \eqref{eq:quadratic-derivatives} and the quadrature formula
\eqref{eq:quadrature}, the approximation from the first three
coefficients takes the form
\begin{equation}\label{eq:quadratic-integrand-truncation}
 \widehat\phi_3(t)=-q_0M_0 W_t+
 2\lambda\int_0^t
 \big[W_s+(W_t-W_s)(1-2q_sW_s^2)\big]M_s\,ds .
\end{equation}
Thus \eqref{eq:quadratic-integrand-truncation} can be evaluated by
ordinary time integration. By \eqref{eq:integrand-error}, the
right-hand side of \eqref{eq:quadratic-error} also bounds
$\E\int_0^T|\phi_s-\widehat\phi_3(s)|^2\,ds$.
Proposition~\ref{prop:smooth-vs-analytic} and
\eqref{eq:integrand-error} show that
$\widehat\phi_n\to\phi$ in $\mathcal L^2(W)$ precisely when $\theta\le1$.
Cont and Lu \cite{CL2016} approximate martingale representation
integrands for Brownian SDE functionals by differentiating a weak
Euler approximation and refining its time mesh.

\providecommand{\bysame}{\leavevmode\hbox to3em{\hrulefill}\thinspace}
\providecommand{\MR}{\relax\ifhmode\unskip\space\fi MR }
\providecommand{\MRhref}[2]{%
  \href{http://www.ams.org/mathscinet-getitem?mr=#1}{#2}
}
\providecommand{\href}[2]{#2}


\begin{thebibliography}{DMY93}

\bibitem[AC26]{AC2026}
A.~Ananova and R.~Cont, \emph{Functional representation and functional calculus
  for controlled paths}, arXiv:2609.06228, 2026,
  \url{https://arxiv.org/abs/2609.06228}.

\bibitem[BMZ15]{BMZ}
R.~Buckdahn, J.~Ma, and J.~Zhang, \emph{Pathwise {Taylor} expansions for random
  fields on multiple dimensional paths}, Stochastic Processes and their
  Applications \textbf{125} (2015), no.~7, 2820--2855,
  \href{https://doi.org/10.1016/j.spa.2015.02.004}
  {doi:10.1016/j.spa.2015.02.004}.

\bibitem[C16]{ContNotes}
R.~Cont, \emph{Functional {It\^o} calculus and functional {Kolmogorov}
  equations},  in: V. Bally, L. Caramellino, R. Cont: Stochastic integration by parts and functional {I}t\^o{}
  calculus,   Springer, 2016, pp.~115--207.
  
  \bibitem[CF10]{CF10}
R.~Cont and D.-A. Fourni{\'e}, \emph{Change of variable formulas for non-anticipative functionals on path space}, Journal of Functional Analysis  \textbf{259}
  (2010), no.~4,  1043--1072.
  
  
  \bibitem[CF13]{CF}
R.~Cont and D.-A. Fourni{\'e}, \emph{Functional {It\^o} calculus and stochastic
  integral representation of martingales}, Annals of Probability \textbf{41}
  (2013), no.~1, 109--133, \href{https://doi.org/10.1214/11-AOP721}
  {doi:10.1214/11-AOP721}.

\bibitem[CL16]{CL2016}
R.~Cont and Y.~Lu, \emph{Weak approximation of martingale representations},
  Stochastic Processes and their Applications \textbf{126} (2016), no.~3,
  857--882, \href{https://doi.org/10.1016/j.spa.2015.10.002}
  {doi:10.1016/j.spa.2015.10.002}.
  
\bibitem[CGP25]{CGP2025}
C.~Cuchiero, X.~Guo, and F.~Primavera, \emph{Functional {It\^o}-formula and
  {Taylor} expansions for non-anticipative maps of c{\`a}dl{\`a}g rough paths},
  arXiv:2504.06164, 2025.




\bibitem[DMY93]{DonatiMartinYor1993}
Catherine Donati-Martin and Marc Yor, \emph{On some examples of quadratic
  functionals of {B}rownian motion}, Advances in Applied Probability
  \textbf{25} (1993), no.~3, 570--584.

\bibitem[DT10]{DelbaenTang2010}
Freddy Delbaen and Shanjian Tang, \emph{Harmonic analysis of stochastic
  equations and backward stochastic differential equations}, Probability Theory
  and Related Fields \textbf{146} (2010), no.~1, 291–336.

\bibitem[DTD23]{DTD}
B.~Dupire and V.~Tissot-Daguette, \emph{Functional expansions},
  arXiv:2212.13628v2, 2023.

\bibitem[Dup19]{Dupire2019}
Bruno Dupire, \emph{Functional {It\^o} calculus}, Quantitative Finance
  \textbf{19} (2019), no.~5, 721--729.

\bibitem[FGR22]{FrizGatheralRadoicic2022}
Peter~K. Friz, Jim Gatheral, and Rado{\v{s}} Radoi{\v{c}}i{\'{c}},
  \emph{Forests, cumulants, martingales}, The Annals of Probability \textbf{50}
  (2022), no.~4, 1418--1445.

\bibitem[Fli83]{Fliess1983}
M.~Fliess, \emph{On the concept of derivatives and {Taylor} expansions for
  nonlinear input-output systems}, The 22nd {IEEE} Conference on Decision and
  Control, 1983, \href{https://doi.org/10.1109/CDC.1983.269598}
  {doi:10.1109/CDC.1983.269598}, pp.~643--646.

\bibitem[JPY97]{jeanblanc1997}
Monique Jeanblanc, Jim Pitman, and Marc Yor, \emph{The {F}eynman--{K}ac formula
  and decomposition of {B}rownian paths}, Computational and applied Mathematics
  \textbf{16} (1997), 27--52.

\bibitem[Kha21]{Khaledian}
A.~Khaledian, \emph{Stochastic {Taylor} expansions for functionals of
  martingales}, Ph.D. thesis, Imperial College London, October 2021.

\bibitem[KP92]{KP1992}
Peter~E. Kloeden and Eckhard Platen, \emph{Numerical solution of stochastic
  differential equations}, Applications of Mathematics, vol.~23,
  Springer-Verlag, Berlin, 1992,
  \href{https://doi.org/10.1007/978-3-662-12616-5}
  {doi:10.1007/978-3-662-12616-5}.

\bibitem[KY00]{KusuokaYoshida2000}
Shigeo Kusuoka and Nakahiro Yoshida, \emph{{Malliavin} calculus, geometric
  mixing, and expansion of diffusion functionals}, Probability Theory and
  Related Fields \textbf{116} (2000), no.~4, 457--484,
  \href{https://doi.org/10.1007/s004400070001} {doi:10.1007/s004400070001}.

\bibitem[LO14]{LO}
C.~Litterer and H.~Oberhauser, \emph{On a {Chen--Fliess} approximation for
  diffusion functionals}, Monatshefte f{\"u}r Mathematik \textbf{175} (2014),
  no.~4, 577--593, \href{https://doi.org/10.1007/s00605-014-0677-4}
  {doi:10.1007/s00605-014-0677-4}.

\bibitem[Nua06]{Nualart2006}
David Nualart, \emph{The {Malliavin} calculus and related topics}, second ed.,
  Probability and Its Applications, Springer-Verlag, Berlin, Heidelberg, 2006.

\bibitem[NY19]{NualartYoshida2019}
David Nualart and Nakahiro Yoshida, \emph{Asymptotic expansion of {Skorohod}
  integrals}, Electronic Journal of Probability \textbf{24} (2019), no.~119,
  1--64, \href{https://doi.org/10.1214/19-EJP310} {doi:10.1214/19-EJP310}.

\bibitem[Shi80]{Shigekawa1980}
Ichiro Shigekawa, \emph{Derivatives of {Wiener} functionals and absolute
  continuity of induced measures}, Journal of Mathematics of Kyoto University
  \textbf{20} (1980), no.~2, 263--289.

\bibitem[Shi04]{Shigekawa2004}
Ichiro Shigekawa,\emph{Stochastic Analysis}, American Mathematical Society, 2004.


\bibitem[Str87]{Stroock1987}
Daniel~W. Stroock, \emph{Homogeneous chaos revisited}, S{\'e}minaire de
  Probabilit{\'e}s XXI, Lecture Notes in Mathematics, vol. 1247, Springer,
  Berlin, Heidelberg, 1987, \href{https://doi.org/10.1007/BFb0077624}
  {doi:10.1007/BFb0077624}, pp.~1--7.

\bibitem[TY23]{TudorYoshida2023}
Ciprian~A. Tudor and Nakahiro Yoshida, \emph{High order asymptotic expansion
  for {Wiener} functionals}, Stochastic Processes and their Applications
  \textbf{164} (2023), 443--492,
  \href{https://doi.org/10.1016/j.spa.2023.07.001}
  {doi:10.1016/j.spa.2023.07.001}.

\bibitem[Yos97]{Yoshida1997}
Nakahiro Yoshida, \emph{{Malliavin} calculus and asymptotic expansion for
  martingales}, Probability Theory and Related Fields \textbf{109} (1997),
  no.~3, 301--342, \href{https://doi.org/10.1007/s004400050134}
  {doi:10.1007/s004400050134}.

\end{thebibliography}
\end{document}